\documentclass[reqno, 11pt, a4paper]{amsart}
\usepackage[a4paper, left=2.5cm, top=2.5cm, right=2.5cm, bottom=2.5cm]{geometry}
\numberwithin{equation}{section}
\usepackage[T1]{fontenc}
\usepackage{lmodern}
\usepackage{amsmath,amssymb,amsthm,mathtools,bm,breqn}
\usepackage{enumitem}
\usepackage{booktabs}
\usepackage{array}
\usepackage{float}
\usepackage{xcolor}
\usepackage{tikz}
\usetikzlibrary{patterns,arrows.meta,calc}
\usepackage[colorlinks=true,linkcolor=blue!50!black,citecolor=blue!50!black,urlcolor=blue!50!black]{hyperref}
\usepackage{aliascnt}
\usepackage[nameinlink,capitalise]{cleveref}
\usepackage{subcaption}
\usepackage{diagbox}
\usepackage{csquotes}
\usepackage[normalem]{ulem}
\usepackage[backend=biber, maxbibnames=5, style=numeric-comp,
            isbn=false, url=false, doi=true, giveninits=true]{biblatex}
\definecolor{setting_blue1}{RGB}{191, 191, 255}
\definecolor{setting_blue2}{RGB}{210, 210, 255}
\definecolor{setting_background}{RGB}{239,236,230}
\definecolor{setting_interface}{RGB}{0,0,255}

\newtheorem{theorem}{Theorem}[section]
\newcommand{\sharedthm}[2]{\newaliascnt{#1}{theorem}\newtheorem{#1}[#1]{#2}\aliascntresetthe{#1}}
\sharedthm{lemma}{Lemma}
\sharedthm{proposition}{Proposition}
\sharedthm{corollary}{Corollary}
\theoremstyle{definition}
\sharedthm{definition}{Definition}
\sharedthm{example}{Example}
\newtheorem{assumption}{Assumption}
\theoremstyle{remark}
\sharedthm{remark}{Remark}
\crefname{assumption}{Assumption}{Assumptions}

\newcommand{\phys}[1]{\widetilde{#1}}           %

\newcommand{\R}{\mathbb{R}}
\newcommand{\dd}{\mathrm{d}}
\newcommand{\tr}{\operatorname{tr}}

\newcommand{\jump}[1]{[\![#1]\!]}            %
\newcommand{\abs}[1]{\lvert#1\rvert}
\newcommand{\norm}[1]{\lVert#1\rVert}

\newcommand{\Th}{\mathcal{T}_h}              %
\newcommand{\Sh}{\mathcal{S}_h}              %
\newcommand{\Vh}[1]{V_h^{#1}}                %
\newcommand{\manifold}{\phys{D}}             %
\newcommand{\tmax}{t_{\max}}

\newcommand{\dJ}[2][\varphi;w]{\dd J_{#2}(#1)}   %
\newcommand{\dilspeed}[1][]{\frac{w}{\abs{\dn\varphi_{#1}}}}       %
\newcommand{\dilspeedS}[1][]{\frac{w}{\abs{\dnS\varphi_{#1}}}}     %
\newcommand{\dilspeedN}[2][]{\frac{w}{\abs{\dnLS[#2]\varphi_{#1}}}}

\newcommand{\ginv}{g^{-1}}
\newcommand{\tginv}{\mathcal{G}}             %
\newcommand{\sqg}{\sqrt{g}}
\newcommand{\ipg}[2]{\langle#1,#2\rangle_{g}} %
\newcommand{\ipgd}[2]{\langle#1,#2\rangle_{\ginv}} %
\newcommand{\dualnorm}[1]{\abs{#1}_{\ginv}}  %
\newcommand{\ggrad}{\nabla_g}                %
\newcommand{\gdiv}{\nabla_g\cdot}            %
\newcommand{\gcurv}{\kappa_g}                %
\newcommand{\trG}{\tr_{\Gamma}}              %
\newcommand{\fff}{\mathrm{I}}                 %
\newcommand{\sff}{\mathrm{I\!I}}              %

\newcommand{\normal}{\bm{n}}                 %
\newcommand{\conormal}{\bm{m}}              %
\newcommand{\snormal}{\bm{N}_{S}}             %
\newcommand{\gnormal}{\bm{\nu}}              %
\newcommand{\normalLS}[1][]{\bm{N}_{#1}}     %

\newcommand{\pnormal}{\phys{\bm{n}}}         %
\newcommand{\psnormal}{\phys{\bm{N}}_{S}}     %
\newcommand{\pconormal}{\phys{\bm{m}}}        %
\newcommand{\pcurv}{\phys{\kappa}}           %

\newcommand{\dn}{\partial_{n}}             %
\newcommand{\dnS}{\partial_{N_S}}            %
\newcommand{\dnLS}[1][]{\partial_{N_{#1}}}            %
\newcommand{\dnu}{\partial_{\nu}}            %
\newcommand{\pgrad}{\phys{\nabla}}           %
\newcommand{\divG}{\operatorname{div}_{\phys\Gamma}} %
\newcommand{\dx}{\,\dd x}
\newcommand{\dS}{\,\dd S}
\newcommand{\dgam}{\,\dd\gamma}              %
\newcommand{\dtau}{\,\dd\tau}
\newcommand{\dpx}{\,\dd\phys{x}}
\newcommand{\dpS}{\,\dd\phys{S}}

\title{Shape calculus for unfitted discretisations on manifolds}

\author[J. Manyer]{Jordi Manyer}
\address{School of Mathematics, Monash University, Clayton, Victoria 3800, Australia}
\email{jordi.manyer@monash.edu}
\author[Z. J. Wegert]{Zachary J. Wegert}
\address{School of Mathematical Sciences, Queensland University of Technology, Brisbane, Queensland 4000, Australia}
\email{wegert@qut.edu.au}

\date{\today}

\begin{document}

\begin{abstract}
We propose discretise-then-differentiate shape calculus for unfitted discretisations on embedded manifolds and for deformed domains described by one or more level-set functions. The proposed framework enables the computation of shape sensitivity information in the context of surfaces, shells, and deformed geometries. All calculations are performed on the parametric domain, so they can be implemented using standard finite element libraries. We corroborate the theoretical findings with numerical experiments, showing that the directional derivatives are exact. The framework is a crucial step towards enabling the computation of exact shape derivatives for high order geometric discretisations.
\end{abstract}

\maketitle

\section{Introduction}\label{sec:intro}

Shape calculus is a mathematical framework for analysing how functionals change, typically under perturbations of the integration domain. The approach has been used in several contexts \cite{DelfourZolesio2011}, most notably in gradient-based shape optimisation. Shape optimisation involves PDE-constrained optimisation problems in which the domain is the optimisation variable. Shape optimisation is a key tool in engineering and physics, with applications spanning solid mechanics, electromagnetism, fluid dynamics, and multi-physics systems \cite{allaire_shape_2021}.

Classically, Hadamard's method of shape calculus (or shape differentiation) involves differentiating functionals with respect to domain transformations \cite{DelfourZolesio2011,sokolowski_introduction_1992}. In the context of shape optimisation, in which the domain is eventually discretised, shape differentiation is typically done by \emph{differentiating-then-discretising} or \emph{discretising-then-differentiating}. In the differentiate-then-discretise approach (also known as the \emph{continuous} approach), differentiation is done in the continuous setting, then discretised. In this context, the domain is often explicitly represented by a body-fitted mesh, implicitly by a level-set function, or by a combination of both \cite{allaire_shape_2021}. When the domain is represented by a body-fitted mesh, the shape derivative is typically used to deform the mesh, whereas when the domain is represented implicitly, the shape derivative is used to infer a suitable update to the level-set function. Both approaches typically require the domain to be much smoother than what is feasible in practice, at least computationally; furthermore, the mesh deformation approach typically suffers from issues with robustness and mesh quality, and is unable to handle topological changes. In this sense, the continuous shape derivatives are not exact for a discretised problem. Nonetheless, the differentiate-then-discretise approach for shape calculus has been widely used in the context of shape optimisation, particularly the level-set approach; we refer to \cite{allaire_shape_2021} and references therein. In contrast, the classical discretise-then-differentiate approach (also known as the \emph{discrete} approach) involves differentiating discretised functionals with respect to mesh deformations \cite{berggren_unified_2010}. This yields, up to machine precision, the exact shape derivative of the discretised functional; however, it poses additional implementation challenges, as well as the same issues as the continuous approach with mesh deformation (i.e., mesh quality, robustness, and topological stiffness).

Recently, Berggren \cite{Berggren2023} proposed a new flavour of discretise-then-differentiate shape calculus based on Delfour dilations \cite{Delfour_2018}. In this approach, a domain is represented by the sign of a level-set function. Directional derivatives are then constructed by locally parametrising the dilated region under a perturbation of the level-set function. The approach is particularly advantageous because of its exactness, i.e., it produces derivatives that are exact for a given problem. In the original construction by Berggren \cite{Berggren2023}, it is assumed that: (i) the level-set function is linear so that within a cell of the background triangulation, the interface is a plane and the dilated region is a polytope; (ii) the boundary of the domain defined by the level-set function does not intersect the boundary of the background triangulation; and (iii) there is only one domain defined by a single level-set function. In recent years, these assumptions have been relaxed and new automatic differentiation methods for computing the directional derivatives have been proposed. Wegert et al.~\cite{Wegert2025Unfitted} relaxed assumption (ii) and proposed a practical approach for computing directional derivatives using automatic differentiation, the latter confirming the mathematical theory of Berggren~\cite{Berggren2023}. Wegert et al.~\cite{Wegert2026Multiphase} used concepts from convex geometry to generalise the theory of \cite{Berggren2023} to arbitrary convex polytopes that arise in the case of multiple intersecting domains defined by multiple level-set functions, thereby relaxing assumption (iii). Unfortunately, an approach to relax assumption (i), i.e. allowing for high-order interfaces within a cell, is yet to be realised. The main roadblock lies in the requirement of cell-wise convexity to construct coarea formulas for the dilated region. A more practical approach to realise high-order interfaces is to construct Berggren's shape calculus in the isoparametric mapping framework of Lehrenfeld \cite{Lehrenfeld2016,LehrenfeldReusken2018}, whereby the mesh is warped with a finite element map, so that the image of the planar interface approximates the zero level set of degree $k$ to order $h^{k+1}$.

Motivated by the above, this paper generalises Berggren's shape calculus to manifolds described by a piecewise-smooth atlas. Concretely, we consider a flat parametric domain in $\mathbb{R}^n$, equipped with a triangulation, and a map into a physical manifold in $\mathbb{R}^m$ that is globally continuous and smooth within each parametric cell. For $m>n$ the image is an embedded $n$-dimensional surface, and for $m=n$ it is a deformed domain. In particular, the isoparametric framework of \cite{Lehrenfeld2016,LehrenfeldReusken2018}, where the map is a finite element function on the background mesh, is naturally accommodated by taking $m=n$.
We moreover take an \emph{intrinsic} viewpoint \cite{Tambyah2026}, such that all quantities are computed on the parametric domain, that is, integrals, derivatives and vector fields are parametric, and the physical geometry enters only through a metric. The resulting expressions can thus be evaluated using standard finite element libraries.

A central feature of our framework is that the parametric cut and the geometry are perturbed independently: the cut moves with the level-set function, while the map, and hence the metric, carries its own perturbation. This setting covers a wide range of scenarios, including the case of a fixed manifold with a moving interface, the case of a fixed interface on a deforming manifold, and the case where both move simultaneously, whether for unrelated reasons or because, as in the isoparametric framework of \cite{Lehrenfeld2016,LehrenfeldReusken2018}, both the map and the linear level-set function are built from the same high-order level-set function. The resulting framework is general and can be used to compute shape sensitivity information in the context of surfaces, shells, and deformed geometries. We are not aware of such a discretise-then-differentiate shape calculus in the literature. 

We validate the framework numerically, both for manifolds of positive codimension ($m>n$) and for deformed domains ($m=n$). The derived shape derivatives are compared against finite differences and automatic differentiation, and agree with the latter up to machine precision.

\section{Problem setting} \label{sec:setting}

Let $D\subset\R^n$, $n \in \{2,3\}$, be a bounded polytope with a conforming simplicial triangulation $\Th$ and set of interior faces $\Sh$. Cells and faces are relatively open, that is open inside the hyperplane that contains them \cite[Remark 6.1]{Berggren2023}.

For $k \geq 1$, let $\Vh{k} \subset H^1(D)$ be the Lagrangian space of continuous functions on $D$ that are polynomials of degree $k$ on each cell of $\Th$.
Given a piecewise-linear level set function $\varphi\in\Vh{1}$, we consider the associated \emph{parametric} domain and interface
\[
  \Omega\coloneqq \{x\in D : \ \varphi(x) < 0\},\qquad \Gamma\coloneqq \{x \in D :\ \varphi(x) = 0\}.
\]

\begin{figure}
  \centering
  \def\svgwidth{0.8\textwidth}
  \input{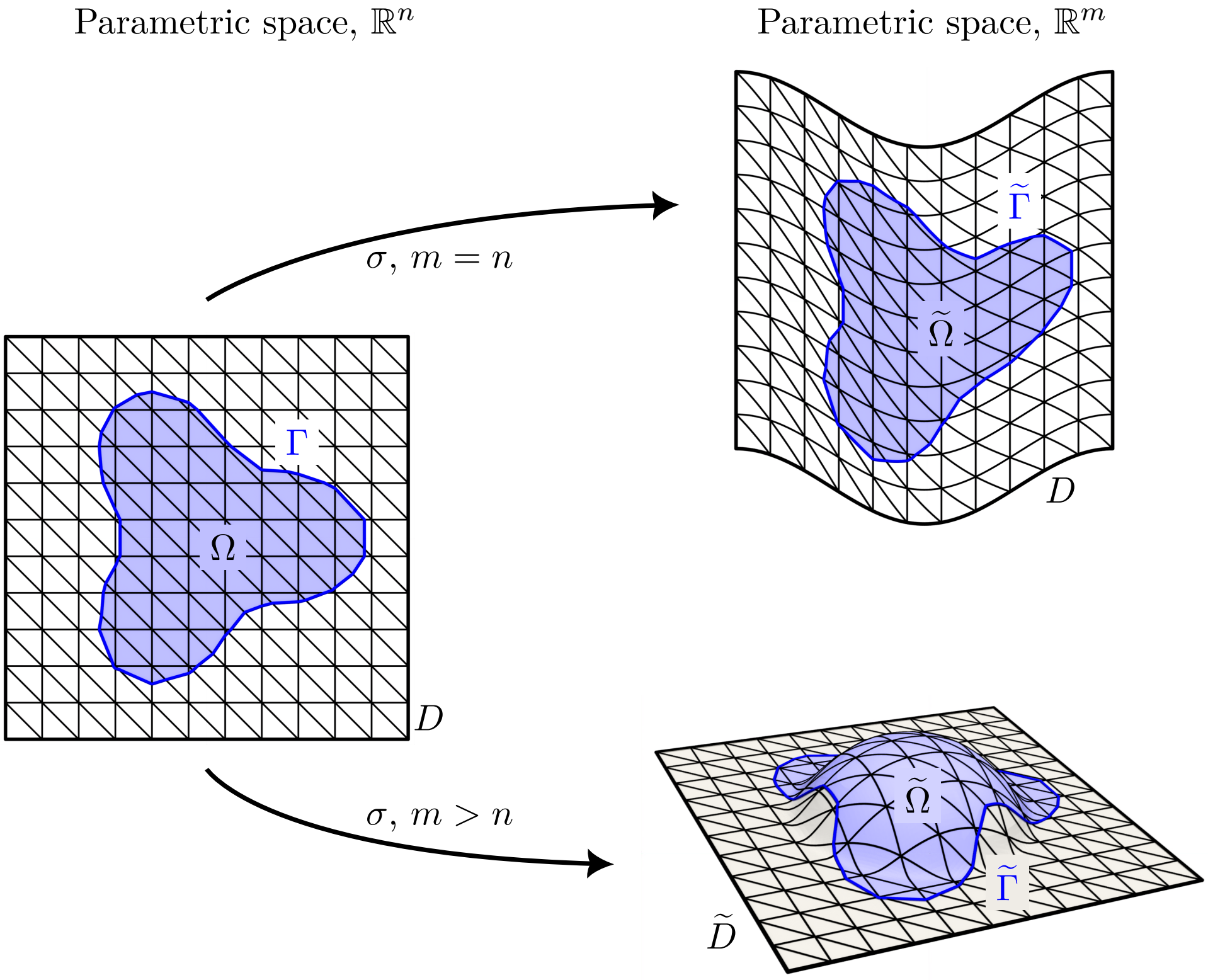}
  \caption{A schematic of the problem setting showing a mapping $\sigma$ from a parametric space $D \subset \R^n$ to a physical space $\manifold \subset \R^m$, as well as the parametric domain $\Omega$ and interface $\Gamma$ and the resulting physical domain $\phys\Omega$ and interface $\phys\Gamma$ under the mapping.}
  \label{fig:setting}
\end{figure}

Let $m \geq n$ and consider a continuous and injective mapping, so-called the \emph{geometrical map}, $\sigma : \overline D \to \R^m$, smooth on each cell in the sense made precise in \cref{ass:map}. The image $\manifold = \sigma(D)$ is a topological manifold of dimension $n$ and codimension $(m-n)$. In the case where $m = n$, $\manifold$ is a warped mesh as in \cite{LehrenfeldReusken2018}. We define the \emph{physical} domain and interface as the images $\phys\Omega \coloneqq  \sigma(\Omega)$ and $\phys\Gamma \coloneqq  \sigma(\Gamma)$. Throughout this work we will denote a parametric object's physical counterpart with a \emph{tilde}, e.g. we write $\phys x = \sigma(x)$. \autoref{fig:setting} shows a schematic of the problem setting.

We consider perturbations of both the linear level set and the geometrical map $\sigma$, in terms of a parameter $t \geq 0$. A perturbation of the linear level set moves the parametric cut, while a perturbation of the geometrical map moves the physical interface as its image under the map.

Let $w \in \Vh{1}$ be either the hat function of a vertex $x_w$ or zero, and $\varphi_t \coloneqq \varphi + t w$. We write $\Omega_t, \Gamma_t$ for the domain and boundary defined by $\varphi_t$. Since $w \geq 0$, the domains $\Omega_t$ shrink as $t$ grows.
Let $\sigma_t$ be a family of maps defining the parametric-to-physical transformation, with $\sigma_0 = \sigma$. We write $\phys \Omega_t \coloneqq \sigma_t(\Omega_t)$ and $\phys \Gamma_t \coloneqq \sigma_t(\Gamma_t)$. Finally, let $\phys f_t$ be a family of integrands on $\sigma_t(D)$.

The objective of this work is to compute analytical shape derivatives, in the sense of \cite{Berggren2023}, of the functionals
\begin{equation}\label{eq:J}
  J_1(t) \coloneqq  \int_{\phys \Omega_t} \phys f_t \dpx \ , \quad
  J_2(t) \coloneqq  \int_{\phys \Gamma_t} \phys f_t \dpS .
\end{equation}

Following \cite{Berggren2023}, we take derivatives as one-sided limits $t \to 0^+$ and write
\begin{equation} \label{eq:dJi}
  \dJ{i} \coloneqq \lim_{t \to 0^+} \big(J_i(t) - J_i(0)\big) / t \ , \quad i = 1,2.
\end{equation}
The results we will obtain also apply to $t \to 0^-$ \cite[Remark 6.2]{Berggren2023} and, under the assumption that the level-set does not cross a mesh vertex, they give the same right-hand sides, as in \cite[Theorem 6.7]{Berggren2023}.

The main contributions of this work will be closed formulas for the shape derivatives $\dJ{1}$ and $\dJ{2}$ given in terms of intrinsic quantities, that is quantities defined on the parametric domain $D$. Namely, \cref{thm:J1,thm:J2} in \cref{sec:dilation} will provide such formulas for the volume and surface integrals, respectively. These formulas will be extended to the case of multiple intersecting domains in \cref{sec:multiphase}, in \cref{thm:J3,thm:J4,thm:J5}. Numerical experiments validating these formulas will be presented in \cref{sec:validation}.

The next section sets up the differential geometry and notation needed to derive these results.

\section{Differential Geometry Tools} \label{sec:diffgeo}

For $r \geq 0$ and $K \in \Th$, we say that a function $f : \overline K \to \R$ belongs to $C^r(\overline K)$ if there exist an open neighborhood $\mathcal{U}_K$ of $\overline K$ and an extension $f_K \in C^r(\mathcal{U}_K)$ such that $f_K = f$ on $\overline K$. Moreover, we denote by $C^r(\Th)$ the broken space of functions $f$ such that $f|_K$ extends to a function in $C^r(\overline K)$ for each $K \in \Th$, with norm $\norm{f}_{C^r(\Th)} \coloneqq \max_{K\in\Th}\norm{f|_K}_{C^r(\overline K)}$. Functions in $C^r(\Th)$ may be discontinuous across faces. Analogously, we define the vector- and matrix-valued spaces $[C^r(\overline K)]^m$ and $[C^r(\overline K)]^{n \times n}$, as well as their broken counterparts $[C^r(\Th)]^m$ and $[C^r(\Th)]^{n\times n}$, component-wise.

We assume that geometrical map $\sigma$ satisfies the following smoothness condition.

\begin{assumption}\label{ass:map}
  The geometrical map is globally continuous, that is, $\sigma \in [C^0(\overline D)]^m$, and injective. Moreover, $\sigma|_K \in [C^2(\overline K)]^m$ for each $K\in\Th$, and $\dd\sigma|_K \in \R^{m\times n}$ has rank $n$ on $\overline K$.
\end{assumption}

Under \cref{ass:map}, for each parametric cell $K$, the map $\sigma|_K$ is a $C^2$ injective immersion and a homeomorphism onto its image. Hence the \emph{physical cell} $\phys K \coloneqq \sigma(K)$ is an $n$-dimensional embedded $C^2$ submanifold of $\R^m$. Its \emph{tangent space} at $\phys x = \sigma(x)$ is the $n$-dimensional subspace of $\R^m$
\[
  T_{\phys x}\phys K \coloneqq \operatorname{range}\dd\sigma(x) = \operatorname{span}\{\partial_1\sigma(x),\dots,\partial_n\sigma(x)\},
\]
where the \emph{covariant basis vectors} $\partial_i\sigma = \partial\sigma/\partial x^i$ are the columns of $\dd\sigma$. After possibly shrinking $\mathcal{U}_K$, the extension $\sigma_K$ is itself a $C^2$ embedding, so the tangent spaces and all quantities derived from the geometry of $\phys K$ are defined up to the boundary of $\phys K$. They are independent of the chosen extension, since the derivatives of $\sigma_K$ on $\overline K$ are determined by $\sigma|_K$. Note that $\sigma$ is only cell-wise smooth, and thus the covariant bases may differ on the two sides of a face.

We define the \emph{metric tensor} $g \coloneqq  \dd\sigma^{T}\dd\sigma$ on each $K$, and $\sqg\coloneqq (\det g)^{1/2}$ \cite{Tambyah2026}. The metric $g$ maps contravariant vectors to covariant ones and, conversely, $\ginv$ maps covariant vectors to contravariant ones. The metric induces inner products on contravariant and covariant vector fields,
\[
  \ipg{\bm a}{\bm b}\coloneqq \bm a\cdot g\,\bm b, \qquad \ipgd{\alpha}{\beta} \coloneqq \alpha \cdot\ginv \beta,
\]
together with the associated norms $\abs{\bm a}_g \coloneqq \ipg{\bm a}{\bm a}^{1/2}$ and $\dualnorm{\alpha} \coloneqq \ipgd{\alpha}{\alpha}^{1/2}$. The product $\alpha\cdot\bm v$ of a covariant and a contravariant vector field is the only product that needs no metric.

Given a \emph{physical scalar field} $\phys f$ on $\phys K$, its \emph{pull-back} to the parametric cell is the scalar field
\[
  f\coloneqq \phys f \circ \sigma.
\]
A \emph{physical vector field} is a map $\phys{\bm v}:\phys K\to\R^m$ that is tangent to $\phys K$, that is, $\phys{\bm v}(\phys x)\in T_{\phys x}\phys K$ for all $\phys x \in \phys K$. Since $\dd\sigma$ has full rank, $\phys{\bm v}$ is uniquely represented by its pull-back, the \emph{parametric vector field} $\bm v : K \to \R^n$ \cite[Section~2.1]{Tambyah2026} defined by
\begin{equation}\label{eq:contra}
  \phys{\bm v}\circ\sigma = \dd\sigma\,\bm v.
\end{equation}
We call $\bm v$ the \emph{contravariant} representation of $\phys{\bm v}$, and $g\,\bm v = \dd \sigma^T(\phys{\bm v} \circ \sigma)$ its \emph{covariant} representation.

Given a $C^1$ physical scalar field $\phys f$, its \emph{physical differential} $\dd\phys f$ is the form that maps a physical vector field $\phys{\bm v}$ to the derivative $\dd\phys f(\phys{\bm v})$ of $\phys f$ along $\phys{\bm v}$. The \emph{physical gradient} $\pgrad\phys f$ is the physical vector field given by this form as $\pgrad\phys f \cdot \phys{\bm v} = \dd\phys f(\phys{\bm v})$ for all physical vector fields $\phys{\bm v}$.

The chain rule gives $\dd\phys f(\phys{\bm v})\circ\sigma=\nabla f\cdot\bm v$, and thus
\begin{equation}\label{eq:covgrad}
  \nabla f = \dd\sigma^T(\pgrad\phys f \circ\sigma),
\end{equation}
that is, the Euclidean gradient $\nabla f$ of the pull-back is the covariant representation of the physical differential and, by extension, of the physical gradient. The contravariant representation of the physical gradient is then
\[
  \ggrad f \coloneqq \ginv \nabla f,
\]
which we call the \emph{intrinsic gradient}. In the same way, the \emph{physical divergence} $\pgrad\cdot\phys{\bm v}$ of a $C^1$ physical vector field is the tangential divergence on $\phys K$ \cite{DziukElliott2013}, and its pull-back is the \emph{intrinsic divergence} \cite{Tambyah2026}, given in terms of the contravariant representation $\bm v$ by 
\begin{equation}\label{eq:piola}
  \gdiv\bm v = \frac{1}{\sqg}\,\nabla\cdot(\sqg\,\bm v).
\end{equation}

We now discuss some properties of the metric.

\begin{lemma}\label{lem:SigmaG}
  Under \cref{ass:map}, $g\in [C^1(\Th)]^{n\times n}$ with values in the symmetric positive definite matrices, and $g$ is tangentially continuous: $\bm a\cdot g_1\bm b=\bm a\cdot g_2\bm b$ on every interior face $S$, for all vectors $\bm a,\bm b$ parallel to $S$.
\end{lemma}
\begin{proof}
  Regularity and positive definiteness are clear. Since $\sigma$ is continuous across $S$, its derivatives along $S$ agree on both sides, $\dd\sigma_1\bm a=\dd\sigma_2\bm a$ for $\bm a$ parallel to $S$, and $\bm a\cdot g_k\bm b=(\dd\sigma_k\bm a)\cdot(\dd\sigma_k\bm b)$.
\end{proof}

\begin{lemma}\label{lem:det}
  Let $g\in\R^{n\times n}$ be symmetric positive definite, $\normal\in\R^n$ a unit vector, and $P\in\R^{n\times(n-1)}$ with orthonormal columns spanning $\normal^{\perp}$, i.e. $P^TP=I_{n-1}$ and $P^T\normal=0$. Then
  \[
    \det(P^TgP)=\det g\,\,(\normal\cdot\ginv\normal).
  \]
\end{lemma}
\begin{proof}
  Define $Q \coloneqq  [P\ \normal] \in \R^{n\times n}$ and $M \coloneqq  Q^TgQ$. The matrix $Q$ is orthogonal, thus $\det(M) = \det g$ and $M^{-1} = Q^T\ginv Q$. The last diagonal entry of $M^{-1}$ is $M^{-1}_{nn} = \normal^T \ginv \normal$. On the other hand, by the cofactor formula $M^{-1} = \operatorname{adj}M / \det M$, and the last diagonal entry of $M^{-1}$ is therefore the determinant of the leading $(n-1)\times(n-1)$ block of $M$ divided by $\det M$. That block is $P^TgP$, which gives $M^{-1}_{nn} = \det(P^TgP) / \det g$. Equating the two expressions for $M^{-1}_{nn}$ and dividing by $\det g$ yields the desired result.
\end{proof}

\subsection{Hyperplane intersections}\label{sec:measures}

The interface and the faces of the mesh are pieces of hyperplanes, each the zero set of an affine function. Indeed, $\Gamma$ is the zero set of $\varphi$ and a face can be seen as the zero set of its associated barycentric coordinate function. Thus, we first study the case of one parametric hyperplane and its image under a smooth map. We will then move to the case of two hyperplanes meeting, and finally specialise to a cut cell and a cut face. 

\subsubsection{Single hyperplane induced by a linear level set.}
Let $\psi$ be a non-constant affine level set on $\R^n$ and $H\coloneqq \{\psi=0\}$ the hyperplane it defines. Its unit normal, the orthogonal projection onto its tangent space, and the normal and tangential derivatives along it are
\begin{equation}\label{eq:nH}
  \normal_H\coloneqq \frac{\nabla\psi}{\abs{\nabla\psi}},\qquad P_H\coloneqq I-\normal_H\normal_H^T,\qquad
  \partial_{\normal_H}\coloneqq \normal_H\cdot\nabla,\qquad \nabla_H\coloneqq P_H\nabla,
\end{equation}
with $\normal_H$ and $P_H$ constant and $\normal_H$ pointing towards $\{\psi>0\}$. By construction, $\normal_H$ is a covariant vector and $P_H$ a covariant 2-tensor. Their physical counterparts, defined on $\sigma(\R^n)$ by $\phys\psi\coloneqq \psi\circ\sigma^{-1}$ and $\phys H\coloneqq \sigma(H)$, are
\begin{equation}\label{eq:pnH}
  \pnormal_H\coloneqq \frac{\pgrad\phys\psi}{\abs{\pgrad\phys\psi}},\qquad
  \phys P_H\coloneqq I-\pnormal_H\pnormal_H^T,\qquad
  \partial_{\pnormal_H}\coloneqq \pnormal_H\cdot\pgrad,\qquad
  \pgrad_{\phys H}\coloneqq \phys P_H\,\pgrad.
\end{equation}

The physical hyperplane $\phys H$ is a hypersurface of $\sigma(\R^n)$ of codimension one. Throughout this work, we will be frequently using the following parametrisation of $\phys H$: let $P$ be as in \cref{lem:det} for $\normal_H$ and fix $x_0\in H$. We then define $\rho_H:\R^{n-1}\to\phys H$ by
\begin{equation} \label{eq:rhoH}
  \rho_H(y) \coloneqq \sigma(x_0 + P y) \ , \quad \text{with} \quad \dd\rho_H = \dd\sigma P,
\end{equation}
which is an injective immersion onto $\phys H$.

For a covariant vector $\normal$, we introduce the following quantities:
\begin{equation}\label{eq:defs}
  \mu[\normal]\coloneqq \sqg\,\dualnorm{\normal},\quad
  \gnormal[\normal]\coloneqq \frac{\ginv\normal}{\dualnorm{\normal}},\quad
  \tginv[\normal]\coloneqq \ginv-\gnormal[\normal]\,\gnormal[\normal]^T,\quad
  \gcurv[\normal]\coloneqq \gdiv\gnormal[\normal].
\end{equation}
In particular, $\gnormal[\normal_H]$ is the contravariant representation of the physical unit normal $\pnormal_H$.

\begin{lemma}\label{lem:physical}
  Let $H$ be as above. Let $\mu_H \coloneqq  \mu[\normal_H]$, $\gnormal_H \coloneqq  \gnormal[\normal_H]$ and $\tginv_H \coloneqq  \tginv[\normal_H]$. Consider $f=\phys f\circ\sigma$ for some $C^1$ function $\phys f$ defined on $\sigma(\R^n)$. Then,
  \begin{enumerate}[label=(\roman*),nosep]
    \item $\dd \phys x  = \sqg\dx$ and $\dd \phys S = \mu_H\dS$ are the pull-backs of the measures on $\sigma(\R^n)$ and $\phys H$.
    \item The unit normal and the normal derivative pull back as
      \[
        \pnormal_H \circ\sigma = \dd\sigma\,\gnormal_H \ , \quad (\partial_{\pnormal_H}\phys f)\circ\sigma = \partial_{\gnormal_H} f.
      \]
    \item The tangential projection and the surface gradient pull back as
    \[
      \phys P_H\,\dd\sigma=\dd\sigma\,\tginv_H\,g \ , \quad (\pgrad_{\phys H}\phys f)\circ\sigma = (\phys P_H \pgrad \phys f) \circ \sigma = \dd\sigma\,\tginv_H\nabla f.
    \]
    In terms of the basis $P$ of $\normal_H^\perp$ of \cref{lem:det}, we have
    \[
      P_H = P P^T \quad \text{and} \quad \tginv_H=P(P^TgP)^{-1}P^T.
    \]
  \end{enumerate}
\end{lemma}
\begin{proof}
  (i) The measure on the image of an injective immersion $\chi:\R^d\to\R^m$, $\phys y = \chi(y)$, pulls back to $\dd \phys y = \det(\dd\chi^T\dd\chi)^{1/2}\dd y$ \cite[Proposition~15.31]{Lee2013}. For $\chi=\sigma$ this gives $\dd \phys x = \sqg\dx$. For $\phys H$, consider $\rho_H$ as in \eqref{eq:rhoH} and take $\chi = \rho_H$. We have $\dd \phys S = \det(P^T\dd\sigma^T\dd\sigma P)^{1/2}\dS = \det(P^TgP)^{1/2}\dS = \mu_H\dS$ by \cref{lem:det}.

  (ii) By \eqref{eq:covgrad}, the contravariant representation of $\pgrad\phys\psi$ is $\ggrad\psi=\ginv\nabla\psi$ and satisfies
  \[
    \pgrad\phys\psi\circ\sigma = \dd\sigma\,\ginv\nabla\psi \ , \quad \text{and} \quad
    \abs{\pgrad\phys\psi} \circ\sigma = \abs{\nabla\psi}_{\ginv}=\abs{\nabla\psi}\,\dualnorm{\normal_H}.
  \]
  Dividing both expressions, we obtain $\pnormal_H\circ\sigma=\dd\sigma\,\ginv\normal_H/\dualnorm{\normal_H}=\dd\sigma\,\gnormal_H$.
  For the second identity, the chain rule gives $\nabla f=\dd\sigma^T(\pgrad\phys f\circ\sigma)$, hence $\gnormal_H\cdot\nabla f=\gnormal_H\cdot\dd\sigma^T(\pgrad\phys f\circ\sigma)=(\dd\sigma\,\gnormal_H)\cdot(\pgrad\phys f\circ\sigma)=(\pnormal_H\cdot\pgrad\phys f)\circ\sigma$.

  (iii) For $\bm a\in\R^n$, we have $(\dd\sigma\,\bm a)\cdot(\dd\sigma\,\gnormal_H)=\bm a\cdot g\gnormal_H$.
  Then, from the definition of $\phys P_H$ and the previous result, we have
  \[
    \phys P_H\,\dd\sigma\,\bm a=\dd\sigma\,\bm a-(\bm a\cdot g\gnormal_H)\,\dd\sigma\,\gnormal_H=\dd\sigma\,(I-\gnormal_H\gnormal_H^Tg)\,\bm a=\dd\sigma\,\tginv_H\,g\,\bm a ,
  \]
  which proves the first result. The second equality is then given by
  \[
  \pgrad_{\phys H}\phys f\circ\sigma=\phys P_H\,\dd\sigma\,\ginv\nabla f=\dd\sigma\,\tginv_H\,g\ginv\nabla f=\dd\sigma\,\tginv_H\nabla f,
  \]
  where the first equality comes from applying $\phys P_H\dd\sigma$ to the contravariant representation $\ggrad f$ of $\pgrad\phys f$.
  Finally, let $Q \coloneqq  P(P^T g P)^{-1}P^T g$, with $P$ as in \cref{lem:det}. We want to show $Q = \tginv_H g$.
  Since $\normal_H \cdot \gnormal_H = \dualnorm{\normal_H} \neq 0$, every $\bm a\in\R^n$ splits uniquely as $\bm a=\bm a_\parallel+\bm a_\perp$ with $\bm a_\parallel\in\normal_H^\perp=\operatorname{range}P$ and $\bm a_\perp\in\operatorname{span}\gnormal_H$. It suffices to evaluate $\tginv_Hg=I-\gnormal_H\gnormal_H^Tg$ and $Q$ on the two pieces. First, both operators vanish on $\bm a_\perp$, since $\gnormal_H\cdot g\gnormal_H=1$ and thus
  \[
    \tginv_Hg\,\gnormal_H=\gnormal_H-\gnormal_H(\gnormal_H\cdot g\gnormal_H)=0 \ , \quad \text{and} \quad P^Tg\gnormal_H=0.
  \]
  Second, both operators are the identity on $\bm a_\parallel$: indeed, we have $\gnormal_H \cdot g \bm a_\parallel = \normal_H \cdot \bm a_\parallel / \dualnorm{\normal_H} = 0$ and thus $\tginv_Hg\,\bm a_\parallel = \bm a_\parallel$. Also, $\bm a_\parallel = P P^T \bm a_\parallel$ and thus $Q \bm a_\parallel = \bm a_\parallel$. Hence both operators coincide and $\tginv_H = Q \ginv = P(P^TgP)^{-1}P^T$.
\end{proof}

The \emph{first} and \emph{second fundamental forms} of $\phys H$ with respect to the unit normal $\pnormal_H$, in the parametrisation $\rho_H$ of \eqref{eq:rhoH}, are the $(n-1)\times(n-1)$ matrices
\begin{equation}\label{eq:fundamental_forms}
  (\fff_H)_{ij}\coloneqq \partial_i\rho_H\cdot\partial_j\rho_H ,\qquad
  (\sff_H)_{ij}\coloneqq \partial_i\rho_H\cdot\partial_j(\pnormal_H\circ\rho_H) ,
\end{equation}
$\fff_H$ is the metric of $\phys H$ in the parametrisation $\rho_H$. $\sff_H$ is also called the Weingarten map in \cite{DziukElliott2013}. It is the tangential gradient of the normal, $\pgrad_{\phys H}\pnormal_H$, evaluated on the coordinate tangent vectors. In the coordinate frame given by $\rho_H$, this map has matrix $\fff_H^{-1}\sff_H$ \cite[Chapter 8]{Lee2018}. The former is usually called the Weingarten tensor, and its eigenvalues are the principal curvatures of the hypersurface $\phys H$.

\begin{lemma}\label{lem:fundamental_forms}
  Let $H$ be as above, and let $\mu_H\coloneqq \mu[\normal_H]$, $\gnormal_H\coloneqq \gnormal[\normal_H]$ and $\tginv_H\coloneqq \tginv[\normal_H]$. Then the fundamental forms \eqref{eq:fundamental_forms} of $\phys H$ are
  \[
    \fff_H=P^TgP ,\qquad
    \sff_H=-\,P^T\big(\partial^2\sigma\cdot\dd\sigma\gnormal_H\big)P ,
  \]
  where $\partial^2\sigma\cdot\dd\sigma\gnormal_H$ is the $n\times n$ matrix with entries $\partial_{kl}\sigma\cdot\dd\sigma\,\gnormal_H$. Moreover,
  \begin{enumerate}[label=(\roman*)]
    \item $\det\fff_H=\mu_H^2$ and $\tginv_H=P\,\fff_H^{-1}P^T$;
    \item any other choice of $\hat P$ in \eqref{eq:rhoH} is of the form $\hat P = PQ$, with $Q \coloneqq P^T\hat P \in \R^{(n-1)\times(n-1)}$ orthogonal. Under this new choice, we have $\hat\fff_H = Q^T \fff_HQ$ and $\hat\sff_H = Q^T\sff_HQ$, and thus the quantities $\det\fff_H$, $P\fff_H^{-1}P^T$ and $\tr(\fff_H^{-1}\sff_H)$ are invariant.
  \end{enumerate}
\end{lemma}
\begin{proof}
  By \eqref{eq:rhoH}, $\partial_i\rho_H=\dd\sigma\,Pe_i$. Thus we can write
  \[
    (\fff_H)_{ij}
    = \partial_i \rho_H \cdot \partial_j \rho_H
    = (\dd\sigma Pe_i) \cdot (\dd\sigma Pe_j)
    = e_i \cdot P^TgP \; e_j.
  \]
  We now turn to $\sff_H$. Let $\xi(y) \coloneqq x_0 + P\,y$, so that $\rho_H = \sigma\circ\xi$ and, by \cref{lem:physical}(ii), $\pnormal_H \circ \rho_H = (\dd\sigma\,\gnormal_H) \circ \xi$. Differentiating $\partial_i \rho_H = (\dd\sigma\,Pe_i)\circ\xi$ once more, we have $\partial_{ij} \rho_H = P_{ki} P_{lj} \, \partial_{kl} \sigma\circ\xi$. Furthermore, we can write
  \[
    \partial_i \rho_H \cdot \big((\dd\sigma\,\gnormal_H)\circ\xi\big) = \big((\dd\sigma\,Pe_i) \cdot (\dd\sigma\,\gnormal_H)\big)\circ\xi = (e_i \cdot P^T g \gnormal_H)\circ\xi = (e_i \cdot P^T \normal_H / \dualnorm{\normal_H})\circ\xi = 0,
  \]
  where the last equality follows from the fact that $\normal_H$ is orthogonal to the range of $P$, i.e., $P^T\normal_H = 0$.
  We can differentiate the above expression and use the chain rule to obtain
  \[
    0 = \partial_j \big( \partial_i \rho_H \cdot ((\dd\sigma\,\gnormal_H)\circ\xi) \big)
    = \partial_{ij} \rho_H \cdot \big((\dd\sigma\,\gnormal_H)\circ\xi\big) + \partial_i \rho_H \cdot \partial_j \big((\dd\sigma\,\gnormal_H)\circ\xi\big).
  \]
  Thus,
  \[
    (\sff_H)_{ij}
    = \partial_i \rho_H \cdot \partial_j (\pnormal_H \circ \rho_H)
    = - \partial_{ij} \rho_H \cdot \big((\dd\sigma\,\gnormal_H)\circ\xi\big)
    = - P_{ki} P_{lj} \, \big(\partial_{kl} \sigma \cdot \dd\sigma\,\gnormal_H\big)\circ\xi ,
  \]
  from which the identity follows. We now turn to the remaining items.

  (i) $\det(P^TgP)=\det g\,(\normal_H\cdot\ginv\normal_H)=\mu_H^2$ by \cref{lem:det} and \eqref{eq:defs}, and $\tginv_H=P(P^TgP)^{-1}P^T$ is \cref{lem:physical}(iii).

  (ii) Since the columns of $P$ and $\hat P$ are orthonormal bases of $\normal_H^\perp$, $\hat P=PP^T\hat P=PQ$ with $Q=P^T\hat P$ orthogonal. The corresponding parametrisation is $\hat\rho_H(y)=\rho_H(Qy)$, so $\partial_i\hat\rho_H=\sum_kQ_{ki}\,\partial_k\rho_H$ and likewise for the normal. This gives $\hat\fff_H=Q^T\fff_HQ$ and $\hat\sff_H=Q^T\sff_HQ$, under which $\det\fff_H$, $P\fff_H^{-1}P^T$ and $\tr(\fff_H^{-1}\sff_H)$ are invariant.
\end{proof}

The $g$-divergence of the $g$-unit normal, $\gcurv[\normal_H]$ in \eqref{eq:defs}, is the curvature of $H$ seen through the metric. By \eqref{eq:piola}, computing it as the divergence of $\gnormal_H=\ginv\normal_H/\dualnorm{\normal_H}$ differentiates $\ginv$, $\sqg$ and $\dualnorm{\normal_H}$. The next lemma trades these derivatives for the second derivatives of the map, which are at hand when $\sigma$ is a finite element function, while $\ginv$ is only evaluated. It is the form used in the implementation of \cref{sec:validation}.

\begin{lemma}\label{lem:curvature}
  Let $H$ be as above, $\gnormal_H$ and $\tginv_H$ as in \cref{lem:physical}, $\fff_H$ and $\sff_H$ as in \cref{lem:fundamental_forms}, and $\kappa_H\coloneqq \gcurv[\normal_H]$. Then, on $H$,
  \begin{enumerate}[label=(\roman*),nosep]
    \item The curvature pulls back as
      \begin{equation}\label{eq:kappaPull}
        \big(\operatorname{div}_{\phys H}\pnormal_H\big)\circ\sigma=\kappa_H ,
      \end{equation}
      where $\operatorname{div}_{\phys H}\phys{\bm v}\coloneqq \tr\big(\pgrad_{\phys H}\phys{\bm v}\big)$ is the tangential divergence along $\phys H$ \cite{DziukElliott2013}.
    \item The curvature is the trace of the Weingarten tensor, and can be computed as
      \begin{equation}\label{eq:weingarten}
        \kappa_H=\tr\big(\fff_H^{-1}\sff_H\big)=-\tr\big(\tginv_H\,\partial^2\sigma\cdot\dd\sigma\gnormal_H\big).
      \end{equation}
  \end{enumerate}
\end{lemma}
\begin{proof}
  (i) By \cref{lem:physical}(ii), $\pnormal_H\circ\sigma=\dd\sigma\,\gnormal_H$ on $\R^n$, so that $\gnormal_H$ is the pull-back of $\pnormal_H$. By definition of $\gdiv$ as the pull-back of the physical divergence, and since the divergence is a scalar, we can write
  \[
    \kappa_H = \gdiv \gnormal_H = (\pgrad\cdot\pnormal_H)\circ\sigma = \tr (\pgrad \pnormal_H) \circ\sigma .
  \]
  From the definition \eqref{eq:pnH} of $\phys P_H$, we have the splitting $\mathrm{I} = \phys P_H + \pnormal_H\pnormal_H^T$, with $\phys P_H \, \pgrad\pnormal_H = \pgrad_{\phys H}\pnormal_H$. Moreover, since $\abs{\pnormal_H} = 1$ on $\sigma(\R^n)$, we have that
  \[
    \tr\big(\pnormal_H\pnormal_H^T\,\pgrad\pnormal_H\big)
    = \pnormal_H^T\,(\pgrad\pnormal_H)\,\pnormal_H
    = \pnormal_H\cdot\partial_{\pnormal_H}\pnormal_H
    = \tfrac12\,\partial_{\pnormal_H}\abs{\pnormal_H}^2
    = 0.
  \]
  Inserting the splitting and using the linearity of the trace, we obtain
  \[
    \pgrad\cdot\pnormal_H=\tr\big(\phys P_H \, \pgrad\pnormal_H\big)+\tr\big(\pnormal_H\pnormal_H^T\,\pgrad\pnormal_H\big)
    = \tr\big(\pgrad_{\phys H}\pnormal_H\big)
    = \operatorname{div}_{\phys H}\pnormal_H ,
  \]
  which is \eqref{eq:kappaPull}.

  (ii) By (i), $\kappa_H$ is the curvature, which is given by the trace of the Weingarten map $\pgrad_{\phys H}\pnormal_H$ \cite{DziukElliott2013}. On the coordinate frame
 $\partial_i\rho_H$ this map has matrix $W = \fff_H^{-1}\sff_H$ \cite[Chapter 8]{Lee2018}, and the trace does not depend on the frame. Then $\kappa_H=\tr(\fff_H^{-1}\sff_H)$. Inserting $\sff_H = -P^T(\partial^2\sigma\cdot\dd\sigma\gnormal_H)P$ and $P\fff_H^{-1}P^T = \tginv_H$ from \cref{lem:fundamental_forms} and using the cyclicity of the trace gives the second identity.
\end{proof}

\begin{remark}
  The expression for the curvature $\kappa_H$ in \cref{eq:defs} requires differentiating $g^{-1}$. Due to the nonlinearity of $g$, this can be cumbersome in practice. As a result, the numerical implementation will instead use the second expression in \cref{eq:weingarten}. Indeed, the latter avoids differentiating $g^{-1}$ explicitly.
\end{remark}

\subsubsection{Hyperplane intersection}
Let $\chi$ be a second non-constant affine function and $F\coloneqq \{\chi=0\}$, with $\normal_F$ and $P_F$ as in \eqref{eq:nH}, and assume $\normal_F\neq\pm\normal_H$, so that $H\cap F$ is an $(n-2)$-plane, that is a point for $n=2$ or a line for $n=3$. The \emph{co-normal} of $H$ within $F$ is defined as the unit vector tangent to $F$, orthogonal to $H\cap F$ and pointing towards $\{\psi>0\}$. It and its physical counterpart are given by
\begin{equation}\label{eq:mFH}
  \conormal_{FH}\coloneqq \frac{P_F\normal_H}{\abs{P_F\normal_H}}=\frac{\nabla_F\psi}{\abs{\nabla_F\psi}} \ , \quad
  \pconormal_{FH}\coloneqq \frac{\phys P_F\,\pnormal_H}{\abs{\phys P_F\,\pnormal_H}}=\frac{\pgrad_{\phys F}\phys\psi}{\abs{\pgrad_{\phys F}\phys\psi}}.
\end{equation}
Exchanging the roles of $H$ and $F$ gives $\conormal_{HF}$ and $\pconormal_{HF}$.

\begin{lemma}\label{lem:conormal}
  In the setting above, let $\gnormal_H\coloneqq \gnormal[\normal_H]$, $\gnormal_F\coloneqq \gnormal[\normal_F]$ and $\tginv_F\coloneqq \tginv[\normal_F]$. Then
  \begin{enumerate}[label=(\roman*),nosep]
    \item The co-normal gets pulled back as
    \[
    \pconormal_{FH}\circ\sigma=\dd\sigma\,\gnormal_{FH} \ , \quad \text{where} \quad
      \gnormal_{FH} \coloneqq  \frac{\tginv_F\normal_H}{\abs{\tginv_F\normal_H}_g} = \frac{\tginv_F\conormal_{FH}}{\abs{\tginv_F\conormal_{FH}}_g}.
    \]
    \item Then angle between the hyperplanes $H$ and $F$ satisfies
    \[
      \ipg{\gnormal_H}{\gnormal_F}=\pnormal_H\cdot\pnormal_F=-\,\pconormal_{HF}\cdot\pconormal_{FH} \ , \quad \text{and} \quad \normal_H\cdot\normal_F=-\,\conormal_{HF}\cdot\conormal_{FH}.
    \]
  \end{enumerate}
\end{lemma}
\begin{proof}
  (i) By \cref{lem:physical}(iii) applied to $F$,
  \[
    (\pgrad_{\phys F}\phys\psi)\circ\sigma
    = \dd\sigma\,\tginv_F\nabla\psi
    = \dd\sigma\,\abs{\nabla\psi}\,\tginv_F \normal_H
  \]
  The vector $\tginv_F\normal_H$ vanishes only if $\ginv\normal_H$ is parallel to $\gnormal_F$, i.e.\ $\normal_H$ parallel to $\normal_F$, which is excluded. Normalising then gives the first result. To get the second expression for $\gnormal_{FH}$, notice that  $\tginv_F\normal_F=\ginv\normal_F-\gnormal_F\dualnorm{\normal_F}=0$, and thus
  \[
  \tginv_F \conormal_{FH} = \tginv_F P_F \normal_H = \tginv_F \normal_H - \tginv_F (\normal_H\cdot\normal_F) \normal_F = \tginv_F \normal_H.
  \]

  (ii) The first equality stems from \cref{lem:physical}(ii) for $H$ and $F$, with which we have
  \[
    \pnormal_H \cdot \pnormal_F = (\dd\sigma\,\gnormal_H) \cdot (\dd\sigma\,\gnormal_F) = \ipg{\gnormal_H}{\gnormal_F}.
  \]
  For the second, note that by assumption $\normal_H \neq \pm\normal_F$ and thus $a = \pnormal_H\cdot\pnormal_F$ satisfies $\abs a < 1$.
  By definition, $\phys \conormal_{FH} = \phys P_F\pnormal_H=\pnormal_H-a\,\pnormal_F$ and $\phys \conormal_{HF} = \phys P_H\pnormal_F=\pnormal_F-a\,\pnormal_H$ are both of length $(1-a^2)^{1/2}$, so
  \[
    \pconormal_{HF}\cdot\pconormal_{FH}=\frac{(\pnormal_F-a\,\pnormal_H)\cdot(\pnormal_H-a\,\pnormal_F)}{1-a^2}=\frac{a-2a+a^3}{1-a^2}=-a .
  \]
  The same identity applies for the parametric conormals.
\end{proof}

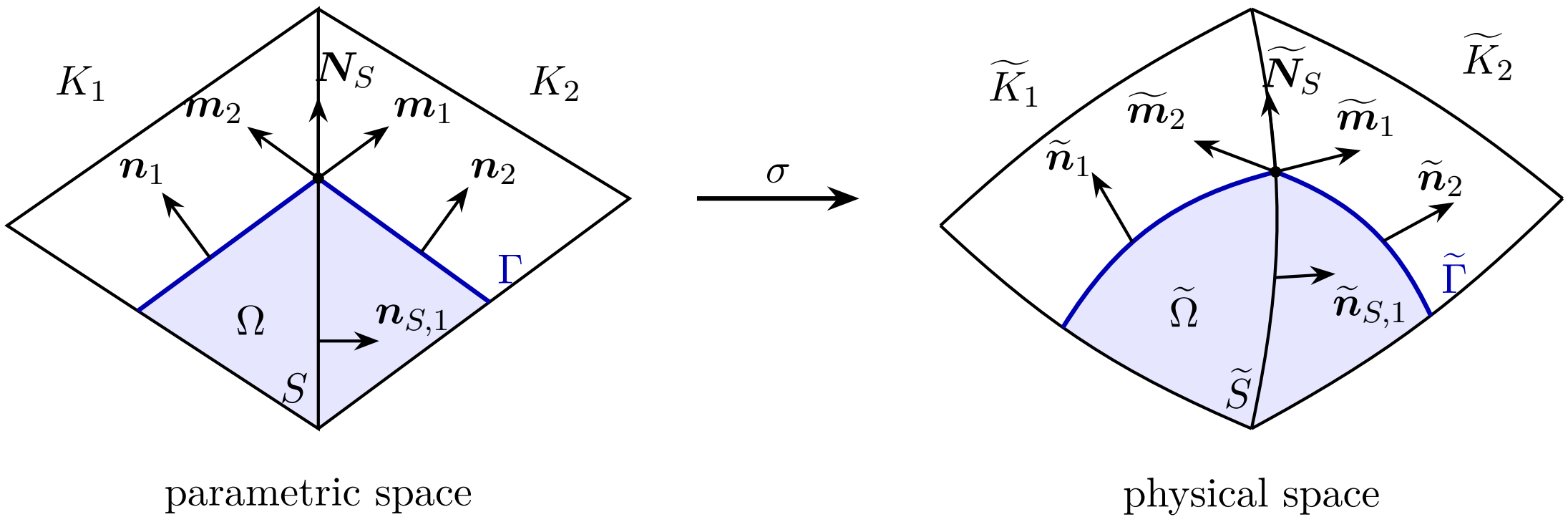
\begin{figure}[htbp]
  \centering
  \begin{tikzpicture}[>=Stealth,scale=1.25,arr/.style={->,thick}]
  \begin{scope}
    \coordinate (A) at (-2.3,0.1);
    \coordinate (B) at (0,-1.4);
    \coordinate (C) at (0,1.7);
    \coordinate (E) at (2.3,0.3);
    \coordinate (P) at (0,0.45);
    \coordinate (QL) at ($(A)!0.42!(B)$);
    \coordinate (QR) at ($(B)!0.55!(E)$);
    \coordinate (M1) at ($(QL)!0.4!(P)$);
    \coordinate (M2) at ($(P)!0.6!(QR)$);
    \coordinate (F) at ($(B)!0.35!(P)$);
    \fill[blue!10] (QL)--(P)--(QR)--(B)--cycle;
    \draw[thick] (A)--(B)--(C)--cycle;
    \draw[thick] (B)--(E)--(C);
    \draw[very thick,blue!70!black] (QL)--(P)--(QR);
    \fill (P) circle (1.2pt);
    \draw[arr] (M1)--($(M1)!0.6cm!90:(P)$);
    \draw[arr] (M2)--($(M2)!0.6cm!90:(QR)$);
    \draw[arr] (F)--($(F)!0.45cm!-90:(P)$);
    \draw[arr] (P)--($(P)!0.6cm!(C)$);
    \draw[arr] (P)--($(P)!0.65cm!180:(QL)$);
    \draw[arr] (P)--($(P)!0.65cm!180:(QR)$);
    \node at (-1.75,1.15) {$K_1$};
    \node at (1.75,1.15)  {$K_2$};
    \node at (-0.5,-0.6)  {$\Omega$};
    \node[blue!70!black] at (1.42,-0.22) {$\Gamma$};
    \node at (-0.18,-1.1) {$S$};
    \node at (-1.3,0.5)   {$\normal_1$};
    \node at (1.3,0.5)    {$\normal_2$};
    \node at (0.7,-0.6) {$\normal_{S,1}$};
    \node at (0.2,1.25)     {$\snormal$};
    \node at (0.78,0.95)  {$\bm m_1$};
    \node at (-0.78,0.95) {$\bm m_2$};
    \node at (0,-1.9) {parametric space};
  \end{scope}
  \draw[->,very thick] (2.8,0.3)--(4.0,0.3) node[midway,above] {$\sigma$};
  \begin{scope}[xshift=6.9cm]
    \coordinate (A) at (-2.3,0.1);
    \coordinate (B) at (0,-1.4);
    \coordinate (C) at (0,1.7);
    \coordinate (E) at (2.3,0.3);
    \path (A) to[bend right=10] coordinate[pos=0.42] (QL) (B);
    \path (B) to[bend right=8]  coordinate[pos=0.55] (QR) (E);
    \path (B) to[bend right=12] coordinate[pos=0.35] (F) coordinate[pos=0.62] (P) (C);
    \path (QL) to[bend left=22] coordinate[pos=0.4] (M1) (P);
    \path (P)  to[bend left=22] coordinate[pos=0.6] (M2) (QR);
    \begin{scope}
      \clip (A) to[bend right=10] (B) to[bend right=8] (E) to[bend right=8] (C)
            to[bend right=8] (A);
      \fill[blue!10] (QL) to[bend left=22] (P) to[bend left=22] (QR)
            -- ($(QR)+(0,-3)$) -- ($(QL)+(0,-3)$) -- cycle;
    \end{scope}
    \draw[thick] (A) to[bend right=10] (B);
    \draw[thick] (B) to[bend right=12] (C);
    \draw[thick] (C) to[bend right=8] (A);
    \draw[thick] (B) to[bend right=8] (E);
    \draw[thick] (E) to[bend right=8] (C);
    \draw[very thick,blue!70!black] (QL) to[bend left=22] (P) to[bend left=22] (QR);
    \fill (P) circle (1.2pt);
    \draw[arr] (M1)--($(M1)!0.6cm!94:(P)$);
    \draw[arr] (M2)--($(M2)!0.6cm!86:(QR)$);
    \draw[arr] (F)--($(F)!0.45cm!-86:(P)$);
    \draw[arr] (P)--($(P)!0.6cm!-3:(C)$);
    \draw[arr] (P)--($(P)!0.65cm!-22:($(P)+(P)-(QL)$)$);
    \draw[arr] (P)--($(P)!0.65cm!22:($(P)+(P)-(QR)$)$);
    \node at (-1.75,1.15) {$\phys K_1$};
    \node at (1.75,1.35)  {$\phys K_2$};
    \node at (-0.5,-0.5)  {$\phys\Omega$};
    \node[blue!70!black] at (1.5,-0.25) {$\phys\Gamma$};
    \node at (-0.1,-1.1)   {$\phys S$};
    \node at (-1.35,0.6)   {$\pnormal_1$};
    \node at (1.4,0.45)    {$\pnormal_2$};
    \node at (0.88,-0.5) {$\pnormal_{S,1}$};
    \node at (0.3,1.25)   {$\psnormal$};
    \node at (0.85,0.9)   {$\pconormal_1$};
    \node at (-0.7,0.95)  {$\pconormal_2$};
    \node at (0,-1.9) {physical space};
  \end{scope}
\end{tikzpicture}
  \caption{Two cut cells sharing a face $S$, for $n=m=2$. Left: the parametric interface $\Gamma$ is piecewise linear, with normals $\normal_k$, face normal $\normal_{S,1}$, in-face normal $\snormal$ to the junction $\Gamma\cap S$, and co-normals $\conormal_k$. Right: physical cuts and cut face, with corresponding physical normals $\pnormal_k$, face normal $\pnormal_{S,1}$, in-face normal $\psnormal$, and co-normals $\pconormal_k$.}
  \label{fig:sketch}
\end{figure}

\paragraph{Cut cells and cut faces.}
We now specialise to the geometry of \cref{fig:sketch}, applying the above cell by cell, with $\sigma$ the map of the cell, which is $C^2$ up to its boundary by \cref{ass:map}. Let $K$ be a \emph{cut cell}, that is $\Gamma_K\coloneqq \Gamma\cap K\neq\emptyset$. On $K$, $\varphi$ is affine and non-constant and $\Gamma_K$ is a piece of the hyperplane $\{\varphi=0\}$. We define
\[
  \normal\coloneqq \frac{\nabla\varphi}{\abs{\nabla\varphi}},\qquad
  \dn\varphi\coloneqq \abs{\nabla\varphi},\qquad
  \phys\varphi\coloneqq \varphi\circ\sigma^{-1},\qquad
  \pnormal\coloneqq \frac{\pgrad\phys\varphi}{\abs{\pgrad\phys\varphi}},
\]
the unit normals of $\Gamma_K$ and of $\phys\Gamma_K\coloneqq \sigma(\Gamma_K)$ pointing out of $\Omega$ and $\phys\Omega$, respectively. For $m=n$ we write $\pcurv\coloneqq \divG\pnormal$ for the summed curvature of $\phys\Gamma_K$, so that $\gcurv[\normal]=\pcurv\circ\sigma$ on $\Gamma_K$ by \cref{lem:curvature}.

We assume throughout that the cut avoids the vertices.
\begin{assumption}\label{ass:vertex}
  $\Gamma$ contains no vertex of $\Th$.
\end{assumption}

Let $S$ be a \emph{cut face}, that is an interior face shared by two cut cells $K_1$ and $K_2$ and met by $\Gamma$ (\cref{fig:sketch}, left), with normals $\normal_1$ and $\normal_2$ as defined above. Let $\lambda_{S,k}$ be the barycentric coordinate of $K_k$ associated to the vertex opposite to $S$: an affine function on $\R^n$ which vanishes on $S$ and is positive on $K_k$. Thus $S$ is a piece of the hyperplane $\{-\lambda_{S,k}=0\}$ with $K_k\subset\{-\lambda_{S,k}<0\}$, and we define
\begin{equation}\label{eq:nS}
  \normal_{S,k}\coloneqq -\frac{\nabla\lambda_{S,k}}{\abs{\nabla\lambda_{S,k}}},\qquad
  \phys\lambda_{S,k}\coloneqq \lambda_{S,k}\circ\sigma_k^{-1},\qquad
  \pnormal_{S,k}\coloneqq -\frac{\pgrad_k\phys\lambda_{S,k}}{\abs{\pgrad_k\phys\lambda_{S,k}}},
\end{equation}
with $\sigma_k\coloneqq \sigma|_{\overline{K_k}}$ and $\pgrad_k$ the gradient on $\overline{\phys K_k}$. We have $\normal_{S,1}=-\normal_{S,2}$, but $\pnormal_{S,1}\neq-\pnormal_{S,2}$ in general. By \cref{ass:vertex}, $\varphi|_S$ is not constant, and thus the two hyperplanes are transversal. At the intersection, we can define the conormals
\begin{equation}\label{eq:NSm}
  \snormal\coloneqq \frac{P_S\normal_k}{\abs{P_S\normal_k}},\qquad
  \conormal_k\coloneqq \frac{P_{\Gamma,k}\normal_{S,k}}{\abs{P_{\Gamma,k}\normal_{S,k}}},\qquad
  \psnormal\coloneqq \frac{\phys P_S\,\pnormal_k}{\abs{\phys P_S\,\pnormal_k}},\qquad
  \pconormal_k\coloneqq \frac{\phys P_{\Gamma,k}\,\pnormal_{S,k}}{\abs{\phys P_{\Gamma,k}\,\pnormal_{S,k}}},
\end{equation}
with $P_S \coloneqq I - \normal_{S,k} \normal_{S,k}^T$, $P_{\Gamma,k} \coloneqq I - \normal_k \normal_k^T$ and likewise with the physical quantities. $\snormal$ and $\psnormal$ are tangent to $S$ and $\phys S$, orthogonal to the junction $\Gamma \cap S$ and $\phys\Gamma \cap \phys S = \sigma(\Gamma\cap S)$, and point out of $\Omega \cap S$ and $\phys\Omega \cap\phys S$. $\conormal_k$ and $\pconormal_k$ are tangent to $\Gamma\cap K_k$ and $\phys\Gamma_{K_k}$, orthogonal to the junction, and pointing outwards towards the junction (\cref{fig:sketch}, right). For $m>n$ all the physical vectors are tangent to the manifold $\manifold$.

\begin{lemma}[Single-valued cuts]\label{lem:cutface}
  Assume \cref{ass:map,ass:vertex}. On a cut face $S$, the quantities $\mu_S$, $\snormal$ and $\psnormal$ do not depend on $k$, and at the junction $\Gamma\cap S$, on the side of $K_k$,
  \begin{equation}\label{eq:junction}
    \ipg{\gnormal_k}{\gnormal_{S,k}}=\pnormal_k\cdot\pnormal_{S,k}=-\,\pconormal_k\cdot\psnormal .
  \end{equation}
\end{lemma}
\begin{proof}
  All three quantities are built from data tangent to $S$, which the two cells share.
  In particular, let $P$ be as in \cref{lem:det} for $\normal_{S,1}=-\normal_{S,2}$. Since the columns of $P$ are tangent to $S$, \cref{lem:SigmaG} gives $P^Tg_1P=P^Tg_2P$. Similarly, $P^T\nabla\varphi_k$ and $\dd\sigma_k\,P$ are the derivatives of $\varphi|_{K_k}$ and $\sigma|_{K_k}$ along the columns of $P$. A derivative along a direction tangent to $S$ only involves values on $S$, which both sides share since $\varphi$ and $\sigma$ are continuous. Consequently, neither depends on $k$.
  Then we have that $\mu_S=\det(P^T g_k P)^{1/2}$ by \cref{lem:det}, $P_S \nabla\varphi_k = P P^T \nabla\varphi_k$ by definition, and $\psnormal\circ\sigma_k$ is the normalisation of $\dd\sigma_k\,P(P^Tg_kP)^{-1}P^T\nabla\varphi_k$ by \cref{lem:conormal}(i) and \cref{lem:physical}(iii), and thus all three quantities are single-valued on $S$.

  Finally, \eqref{eq:junction} is \cref{lem:conormal}(ii) applied to the hyperplanes $\{\varphi=0\}$ and $\{\lambda_{S,k}=0\}$.
\end{proof}

\section{Dilation calculus with a metric}\label{sec:dilation}

Following \cref{sec:setting}, we consider a family of perturbations $(\varphi_t, \sigma_t)$ given by a parameter $t \geq 0$. Also, define $f_t \coloneqq \phys f_t \circ \sigma_t$. We denote quantities defined by $t$ with a subindex $t$, e.g., $g_t = \dd\sigma_t^T \dd\sigma_t$ or $f_t$. For convenience, we will drop the $0$ subindex for the quantities at $t=0$, and will denote with a dot a derivative with respect to $t$ at a fixed parametric point, e.g. $\dot g$ or $\dot f$. The following assumption holds throughout.

\begin{assumption}\label{ass:small}
  There is $\tmax > 0$ such that, for each $K \in \Th$, the set $\Gamma_t\cap K$ is either empty for all $t\in(0,\tmax]$ or non-empty for all $t\in(0,\tmax]$.
\end{assumption}

\Cref{ass:small,ass:vertex} are also taken as assumptions in \cite{Berggren2023}. We also require some regularity in $t$.

\begin{assumption}\label{ass:reg}
  For each $t\in[0,\tmax]$, $g_t$ has the properties of \cref{lem:SigmaG}. Moreover, the maps
  \[
    t\mapsto g_t\in [C^1(\Th)]^{n\times n} \quad \text{and} \quad t\mapsto f_t\in C^r(\Th)
  \]
  are continuous, and the following limits exist in the corresponding $C^0(\Th)$ norms
  \[
    \dot g \coloneqq  \lim_{t\to0^+}\frac{g_t-g}{t} \in [C^0(\Th)]^{n\times n}, \quad
    \dot f \coloneqq  \lim_{t\to0^+}\frac{f_t-f}{t} \in C^0(\Th).
  \]
\end{assumption}

Let $\normal_t$ be the unit normal of $\Gamma_t$ and $\mu_t \coloneqq  \sqrt{g_t}\,\abs{\normal_t}_{g_t^{-1}}$. By \cref{lem:physical}, we can rewrite the functionals in \cref{eq:J} as integrals over the reference configuration, namely
\begin{equation}\label{eq:J-param}
  J_1(t) = \int_{\Omega_t} f_t\,\sqrt{g_t}\dx \ , \quad 
  J_2(t) = \int_{\Gamma_t} f_t\,\mu_t\dS .
\end{equation}

Define $E_t \coloneqq \Omega \setminus \overline \Omega_t$ as the part of the reference domain that is removed by the perturbation. We now state and prove the main results. We start with the volume integral $J_1$.

\begin{theorem}\label{thm:J1}
  Under \cref{ass:reg} with $r=0$,
  \begin{equation}\label{eq:dJ1}
    \dJ{1}
    =\int_{\Omega}\Big(\dot f+\tfrac12\,f\,\tr(\ginv\dot g)\Big)\sqg\dx
    - \int_{\Gamma} f\,\dilspeed\,\sqg\dS .
  \end{equation}
\end{theorem}
\begin{proof}
  Let $F_t\coloneqq f_t\sqrt{g_t}$. By \cref{ass:reg} and Jacobi's formula, $(F_t-F)/t$ converges in $C^0(\Th)$ to $\dot F=\big(\dot f+\tfrac12f\tr(\ginv\dot g)\big)\sqg$. If $w=0$ the domain does not move and we are done. Otherwise $\Omega\setminus\Omega_t$ equals $E_t$ up to a null set, so
  \[
    J_1(t)-J_1(0)=\int_{\Omega}(F_t-F)\dx - \int_{E_t} F_t \dx .
  \]
  The first term divided by $t$ tends to $\int_\Omega\dot F\dx$. For the second, \cite[Lemma~6.6]{Berggren2023} states that, for each {convex} polytope $K$ and $q\in C^0(\overline{E_t\cap K})$,
  \begin{equation}\label{eq:coarea}
    \int_{E_t\cap K}q\dx = \int_0^t\!\!\int_{\Gamma_\tau\cap K}q\,
    \dilspeed[\tau]\dS\dtau .
  \end{equation}
  First lets take $q = 1$ in \cref{eq:coarea}. Since $\dilspeed[\tau]$ is bounded, we obtain
  \[
    \abs{E_t} = {\sum_{K}}\int_{E_t\cap K}{1}\dx \leq C \int_0^t 1 \dtau \leq C t.
  \]
  Moreover, since $F_t$ converges uniformly to $F$ we have
  \[
    \int_{E_t} F_t \dx = \int_{E_t} F \dx + \int_{E_t} (F_t - F) \dx \leq \int_{E_t} F \dx + \abs{E_t} \norm{F_t - F}_{C^0(\Th)} = \int_{E_t} F \dx + o(t) .
  \]
  Define $\alpha(\tau) \coloneqq  \sum_K \int_{\Gamma_\tau\cap K} F \, w/\abs{\dn\varphi_\tau} \dS$.
  We now take $q = F$ in \cref{eq:coarea}, which yields $\int_{E_t} F \dx = \int_0^ta(\tau)\dtau$. Under \cref{ass:small,ass:vertex} the vertices of the polytopes $\Gamma_\tau \cap K$ depend continuously on $\tau \in [0,\tmax]$ and the integrand is continuous on $\overline K\times[0,\tmax]$, so $\alpha$ is continuous at $0$ and thus
  \[
    t^{-1} \int_{E_t}F_t\dx \to \alpha(0) = \sum_K \int_{\Gamma\cap K} F \,\dilspeed \dS.
  \]
\end{proof}

\begin{remark}[relation to {\cite[Theorem~5.1]{Berggren2023}}]\label{rem:berggren51}
  Let $F_t\coloneqq f_t\sqrt{g_t}$, so that $J_1(t)=\int_{\Omega_t}F_t\dx$ is a Euclidean volume integral over the parametric cut, perturbed as in \cite[Eq.~(5.11)]{Berggren2023}. If, in addition to \cref{ass:reg}, $t\mapsto F_t$ is differentiable on $[0,\tmax]$ with $t\mapsto\dot F_t$ continuous into $C^0(\Th)$, then \cite[Theorem~5.1]{Berggren2023} applies and gives
  \[
    \dJ{1} = \int_{\Omega}\dot F\dx-\int_{\Gamma}F\,\dilspeed\dS ,
  \]
  which is \eqref{eq:dJ1} by Jacobi's formula, $\dot F=\big(\dot f+\tfrac12 f\tr(\ginv\dot g)\big)\sqg$.
  In contrast, \Cref{thm:J1} only assumes that the derivative exists at $t=0$, not on the whole interval as in \cite[Theorem~5.1]{Berggren2023}. The proof above is the argument behind that theorem, stated as a consequence of \cite[Theorem~6.7]{Berggren2023}, under this weaker assumption.
\end{remark}

We now focus on $J_2$, for which we need the following intermediary lemma.

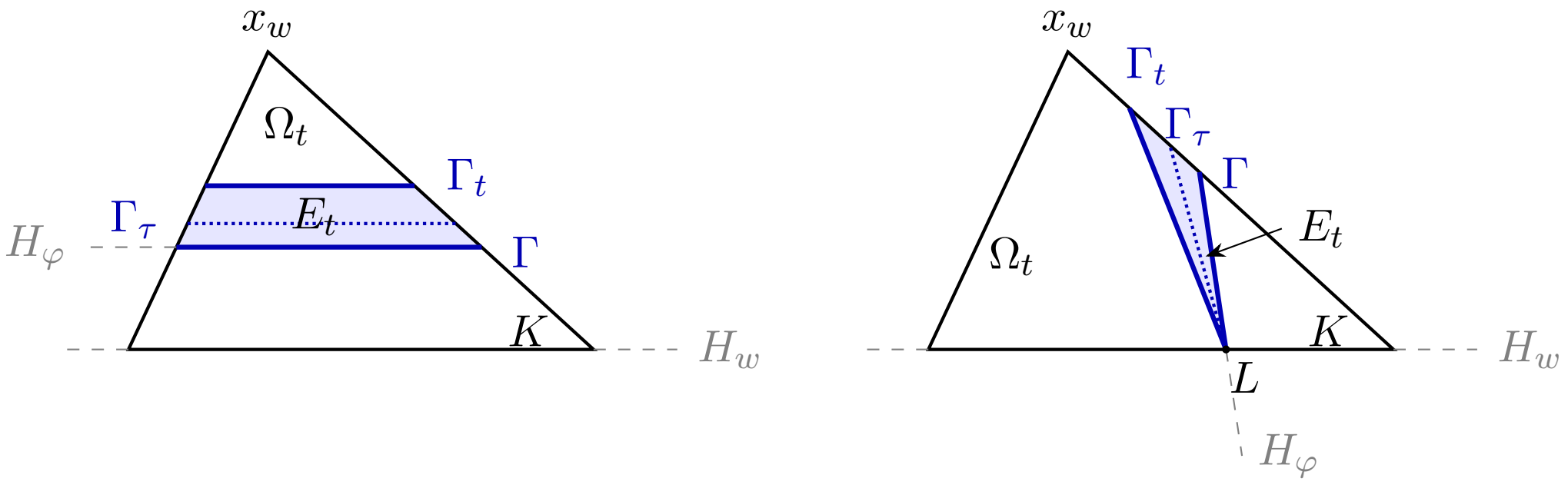
\begin{figure}[htbp]
  \centering
  \begin{tikzpicture}[>=Stealth,scale=0.8]
  \begin{scope}
    \coordinate (A) at (0,0);
    \coordinate (B) at (5,0);
    \coordinate (C) at (1.5,3.2);
    \coordinate (G0l) at (0.516,1.1);   \coordinate (G0r) at (3.797,1.1);
    \coordinate (Gtaul) at (0.635,1.354); \coordinate (Gtaur) at (3.519,1.354);
    \coordinate (Gtl) at (0.825,1.76);  \coordinate (Gtr) at (3.075,1.76);
    \fill[blue!10] (G0l)--(G0r)--(Gtr)--(Gtl)--cycle;
    \draw[thick] (A)--(B)--(C)--cycle;
    \draw[dashed,gray] (A)--++(-0.7,0);
    \draw[dashed,gray] (B)--++(0.9,0);
    \draw[dashed,gray] (G0l)--++(-1.0,0);
    \draw[very thick,blue!70!black] (G0l)--(G0r);
    \draw[thick,blue!70!black,densely dotted] (Gtaul)--(Gtaur);
    \draw[very thick,blue!70!black] (Gtl)--(Gtr);
    \node at (1.5,3.5) {$x_w$};
    \node at (1.7,2.4) {$\Omega_t$};
    \node at (4.3,0.2) {$K$};
    \node at (2.0,1.43) {$E_t$};
    \node[blue!70!black,anchor=west] at (3.95,1.05) {$\Gamma$};
    \node[blue!70!black,anchor=east] at (0.5,1.4) {$\Gamma_\tau$};
    \node[blue!70!black,anchor=west] at (3.25,1.85) {$\Gamma_t$};
    \node[gray,anchor=west] at (5.95,0) {$H_w$};
    \node[gray,anchor=east] at (-0.5,1.1) {$H_\varphi$};
  \end{scope}
  \begin{scope}[xshift=8.6cm]
    \coordinate (A) at (0,0);
    \coordinate (B) at (5,0);
    \coordinate (C) at (1.5,3.2);
    \coordinate (L)    at (3.2,0);
    \coordinate (Q0)   at (2.914,1.907);
    \coordinate (Qtau) at (2.595,2.198);
    \coordinate (Qt)   at (2.162,2.595);
    \fill[blue!10] (L)--(Q0)--(Qt)--cycle;
    \draw[thick] (A)--(B)--(C)--cycle;
    \draw[dashed,gray] (A)--++(-0.7,0);
    \draw[dashed,gray] (B)--++(0.9,0);
    \draw[dashed,gray] (L)--($(Q0)!1.6!(L)$);
    \draw[very thick,blue!70!black] (L)--(Q0);
    \draw[thick,blue!70!black,densely dotted] (L)--(Qtau);
    \draw[very thick,blue!70!black] (L)--(Qt);
    \fill (L) circle (1.2pt);
    \node at (1.5,3.5) {$x_w$};
    \node at (0.9,1.0) {$\Omega_t$};
    \node at (4.3,0.2) {$K$};
    \node[blue!70!black] at (3.3,1.9) {$\Gamma$};
    \node[blue!70!black] at (2.8,2.4) {$\Gamma_\tau$};
    \node[blue!70!black] at (2.35,3.05) {$\Gamma_t$};
    \node at (3.4,-0.3) {$L$};
    \node[gray,anchor=west] at (5.95,0) {$H_w$};
    \node[gray,anchor=west] at ($(Q0)!1.6!(L)$) {$H_\varphi$};
    \draw[->] (3.8,1.3) node[right] {$E_t$} -- (2.98,1.0);
  \end{scope}
\end{tikzpicture}
  \caption{The strip $E_t\cap K$ (shaded) in a cut cell, for $n=2$, with $H_\varphi = \{\varphi=0\}$ and $H_w = \{w=0\}$. The hat function $w$ of the vertex $x_w$ vanishes on the opposite edge. Left: $H_\varphi\parallel H_w$, the slices are parallel and $w$ is bounded below on $E_t\cap K$. Right: $H_\varphi$ and $H_w$ meet at the point $L$, through which all slices $\Gamma_\tau$, $0 \leq \tau \leq t$, pass. $w$ vanishes on $\overline{E_t\cap K}$ only at $L$, and $\operatorname{dist}(x,L)\leq C\,w(x)$ on $E_t\cap K$.}
  \label{fig:wedge}
\end{figure}

\begin{lemma}\label{lem:frozen}
  Let $w$ be a hat function, $t\in(0,\tmax]$, and let $g$ with the properties of \cref{lem:SigmaG} and $f\in C^1(\Th)$ be independent of $t$. Then
  \begin{equation}\label{eq:frozen}
  \begin{aligned}
    \int_{\Gamma}f\,\mu\dS-\int_{\Gamma_t}f\,\mu_t\dS
    =\int_0^t\bigg[&\sum_{K\in\Th}\int_{\Gamma_\tau\cap K}
      \big(\partial_{\gnormal_\tau}f+\gcurv[\normal_\tau]f\big)\dilspeed[\tau]\,\sqg\dS\\
    &-\sum_{S\in\Sh}\int_{\Gamma_\tau\cap S}
      \jump{f\,\ipg{\gnormal_\tau}{\gnormal_S}}\,\dilspeedS[\tau]\,\mu_S\dgam\\
    &{-\int_{\Gamma_\tau\cap \partial D}
      f\,\ipg{\gnormal_\tau}{\gnormal_{\partial D}}\,\dilspeedN[\tau]{\partial D}\,\mu_{\partial D}\dgam}\bigg]\dtau ,
  \end{aligned}
  \end{equation}
  where $\gnormal_\tau\coloneqq \gnormal[\normal_\tau]$, $\jump{f\,\ipg{\gnormal_\tau}{\gnormal_S}}=\sum_{k=1,2}f_k\,\langle\gnormal_{\tau,k},\gnormal_{S,k}\rangle_{g_k}$ and $k$ refers to the two neighbors of the face $S$. We denote by $\normal_{\partial D}$ the outward unit normal on $\partial D$, with $\gnormal_{\partial D}\coloneqq \gnormal[\normal_{\partial D}]$ and $\mu_{\partial D}\coloneqq \mu[\normal_{\partial D}]$.
\end{lemma}
\begin{proof}
  We loosely follow the proof of \cite[Theorem~6.11]{Berggren2023}.

  \emph{Step 1: building a normal field on $E_t$.} On $E_t$ we have $\varphi < 0 < \varphi + t w$, thus $w > 0$. With a small abuse of notation, we can then define a function $\tau \coloneqq  -\varphi / w$, which takes values in $(0,t)$ and is smooth in each cell. The level sets of $\tau$ correspond to slices $\Gamma_\tau$, that is
  \[
    \Gamma_\tau = \{ x \in E_t : \varphi + \tau w = 0 \} = \{ x \in E_t : \tau(x) = \tau \}.
  \]
  Moreover, we have that
  \[
    \nabla \tau = -\bm c_\tau / w \ , \quad \bm c_\tau \coloneqq  \nabla\varphi_\tau|_K = \nabla\varphi + \tau \nabla w.
  \]
  Note that $\bm c_\tau$ is a vector field that is constant in $x$ for fixed $\tau$, affine in $\tau$, and parallel to $\normal_\tau$.

  We now motivate the construction of a normal vector field $\mathbf N_t$ on the strip $E_t$. From \eqref{eq:defs}, we know that $\normal_\tau \cdot \sqg \, \gnormal_\tau = \mu_\tau$. Thus, we can re-interpret the integral $\int_{\Gamma_\tau}f\,\mu_\tau\dS$ as the flux of $\sqg \, \gnormal_\tau$ through $\Gamma_\tau$. We would like to extend this flux field to the entire strip $E_t$.
  To do so, on $E_t \cap K$ we define
  \[
    \mathbf N_t(x) \coloneqq  \mathbf N\big(x,\tau(x)\big),\qquad \mathbf N(x,\tau)\coloneqq \sqrt{g(x)}\ \gnormal_\tau(x) .
  \]
  Its divergence is given by
  \[
    \nabla\cdot\mathbf N_t = (\nabla\cdot\mathbf N)(x,\tau(x)) + \partial_\tau \mathbf N(x,\tau(x))\cdot\nabla\tau(x) ,
  \]
  where $\nabla\cdot$ is always the spatial divergence, i.e.\ in $x$ at fixed $\tau$, and $\partial_\tau$ the derivative in $\tau$ at fixed $x$.
  For the first term, we use \eqref{eq:piola} and then \eqref{eq:defs} to obtain
  \[
    \nabla\cdot\mathbf N
    = \nabla\cdot\big(\sqg\,\gnormal_\tau\big)
    = \sqg\,\gdiv\gnormal_\tau
    = \sqg\,\gcurv[\normal_\tau] .
  \]
  The second term vanishes. Since $\ipg{\gnormal[\normal_\tau]}{\gnormal[\normal_\tau]} = 1$ constant for all $\tau$, the derivative $\partial_\tau\gnormal[\normal_\tau]$ is $g$-orthogonal to $\gnormal[\normal_\tau]$, thus orthogonal to $g\,\gnormal[\normal_\tau] = \bm c_\tau/\abs{\bm c_\tau}_{\ginv}$, and thus orthogonal to $\nabla\tau$ since $\nabla\tau$ is parallel to $\bm c_\tau$. Hence we have
  \begin{equation}\label{eq:divnu}
    \nabla\cdot\mathbf N_t=\sqg\,\gcurv[\normal_\tau],\qquad
    \mathbf N_t\cdot\nabla f=\sqg\,\partial_{\gnormal_\tau}f
    \qquad\text{on }\Gamma_\tau\cap K .
  \end{equation}
  The full gradient is, by the same chain rule,
  \[
    \nabla\mathbf N_t = (\nabla\mathbf N)(x,\tau(x)) + \nabla\tau(x)\,\big(\partial_\tau\mathbf N(x,\tau(x))\big)^T .
  \]
  Since $g$ is $C^1$ and $\bm c_\tau$ is affine in $\tau$ and nonzero for $\tau\in[0,t]$ by \cref{ass:small}, $\nabla\mathbf N$ and $\partial_\tau\mathbf N$ are bounded on $\overline K\times[0,t]$, while $\abs{\nabla\tau}=\abs{\bm c_\tau}/w$. Hence $\mathbf N_t$ is $C^1$ on $E_t\cap K$, where $w>0$, with
  \begin{equation}\label{eq:gradN}
    \abs{\nabla\mathbf N_t} \leq C(1 + 1/w) .
  \end{equation}

  \emph{Step 2: regularity of $\mathbf N_t$.}
  The set $E_t\cap K$ is a convex polytope. Following \cite{Berggren2023}, we would like to apply the Gauss--Green formula for Sobolev functions on Lipschitz domains to $f\mathbf N_t$, on each $E_t\cap K$. For this, we need to show that $\mathbf N_t \in W^{1,1}(E_t\cap K)^n\cap L^\infty$. By \eqref{eq:gradN}, $\nabla\mathbf N_t$ is integrable if $1 / w$ also is, which we show next.

  Consider the planes $H_\varphi\coloneqq \{\varphi=0\}$ and $H_w\coloneqq \{w=0\}$ of the affine extensions from $K$, which are distinct by \cref{ass:vertex}. Recall the hat function is given by $w(x) = \operatorname{dist}(x, H_w)/h$, with $h$ the distance from $x_w$ to $H_w$, so that $w = 1$ at $x_w$ and $w = 0$ on $H_w$. \\
  If $H_w$ and $H_\varphi$ are parallel (\cref{fig:wedge}, left), we have $w(x) \geq \min\{ \operatorname{dist}(\Gamma_t, H_w)/h , \operatorname{dist}(H_\varphi, H_w)/h\} > 0$ on $E_t\cap K$, and thus $1/w$ is integrable. \\
  If $H_w$ and $H_\varphi$ are not parallel (\cref{fig:wedge}, right), they meet in a set $L = H_w \cap H_\varphi$ of codimension two, around which the planes $\Gamma_\tau$ pivot. Then for all $x \in E_t \cap K$ we have $\abs{\varphi} < t \, w $ and since $\varphi$ and $w$ are affine on $K$ with independent gradients, we can project $x$ onto $H_w$ and use the triangule inequality to bound $\operatorname{dist}(x,L) \leq C (\abs{\varphi(x)} + w(x)) \leq C \; w(x)$.
  Thus we have $1 / w \leq C/\operatorname{dist}(x,L)$, and then
  \[
    \int_{E_t\cap K} \abs{\nabla \mathbf N_t} \dx
    \leq C\int_{E_t\cap K}\Big(1+\frac1w\Big)\dx
    \leq C\,\abs{E_t\cap K}+C\int_{K}\frac{\dx}{\operatorname{dist}(x,L)}<\infty ,
  \]
  where the last integral is finite because $L$ has codimension two.
  Therefore, in both cases, $\nabla \mathbf N_t$ is integrable and $\mathbf N_t\in W^{1,1}(E_t\cap K)^n\cap L^\infty$.

  \emph{Step 3: integration by parts.}
  As a consequence, the Gauss--Green formula for Sobolev functions on Lipschitz domains \cite[\S4.3]{EvansGariepy2015} applies to $f\mathbf N_t$ on each $E_t\cap K$. In each cell, we have
  \begin{equation}\label{eq:gauss--green}
    \int_{E_t\cap K} \nabla \cdot (f \mathbf N_t) \dx = \int_{\partial (E_t\cap K)} f \mathbf N_t \cdot \normal_{\partial (E_t\cap K)} \dS.
  \end{equation}
  Up to null sets, the boundary $\partial (E_t\cap K)$ can be split into the part interior to the cell, $\partial E_t \cap K$, and the part on the faces, $E_t \cap \partial K$. Taking the product rule for the divergence, and summing over the cells, as in \cite[Eq.~(6.32)]{Berggren2023}, we obtain
  \begin{equation}\label{eq:ibp}
  \begin{aligned}
    \sum_{K\in\Th}\int_{E_t\cap K}\big(f\,\nabla\cdot\mathbf N_t+\mathbf N_t\cdot\nabla f\big)\dx
    =\int_{\partial E_t}f\,\normal_E\cdot\mathbf N_t\dS
    &+\sum_{S\in\Sh}\int_{E_t\cap S}\sum_{k=1,2}f_k\,\normal_{S,k}\cdot\mathbf N_{t,k}\dS\\
    &+\int_{E_t\cap \partial D} f\,\normal_{\partial D}\cdot\mathbf N_{t}\dS,
  \end{aligned}
  \end{equation}
  with $\normal_E$ the unit normal pointing out of $E_t$. Each interior face is reached from its two neighbours with opposite normals $\normal_{S,1}=-\normal_{S,2}$, but with different traces $f_k$ and $\mathbf N_{t,k}$, so the two contributions do not cancel. The final term corresponds to the contribution for which $E_t$ intersects $\partial D$, this case is discussed in \cite{Wegert2025Unfitted}.

  \emph{Step 4: identifying the three terms.} By \eqref{eq:divnu} and \eqref{eq:coarea}, the left-hand side of \eqref{eq:ibp} is the first sum in \eqref{eq:frozen}.
  We now look at the first term in the right-hand side of \eqref{eq:ibp}. Up to a null set
  \[
    \partial E_t = \Gamma^+ \cup \Gamma_t^+ \ , \quad \text{where} \quad \Gamma^+ = \Gamma \cap \{ w>0 \} \ , \ \Gamma_t^+ = \Gamma_t \cap \{ w>0 \} .
  \]
  On $\Gamma^+$, we have $\normal_E\cdot\mathbf N_t = \normal\cdot(\sqg\,\gnormal[\normal]) = \mu[\normal]$. On $\Gamma_t^+$, we have $\normal_E\cdot\mathbf N_t = (-\normal_t)\cdot(\sqg\,\gnormal[\normal_t]) = -\mu[\normal_t]$.
  Where $w=0$ the two cuts coincide, with the same normals up to a null set, so the integrals of $f\mu[\normal]$ over $\Gamma\cap\{w=0\}$ and of $f\mu[\normal_t]$ over $\Gamma_t\cap\{w=0\}$ are equal and may be added to both terms. Therefore, we have
  \[
    \int_{\partial E_t}f\,\normal_E\cdot\mathbf N_t\dS = \int_{\Gamma} f \, \mu[\normal] \, \dS - \int_{\Gamma_t} f \, \mu[\normal_t] \, \dS.
  \]
  Finally, we turn to the last two terms in the right-hand side of \eqref{eq:ibp}. On a cut face $S$,
  \[
    \normal_{S,k}\cdot\mathbf N_{t,k} =\sqrt{g_k}\ \frac{\normal_{S,k}\cdot g_k^{-1}\normal_{{t}}}{\abs{\normal_{{t}}}_{g_k^{-1}}} =\langle\gnormal_{{{t}},k},\gnormal_{S,k}\rangle_{g_k}\ \mu_S
    , \quad \text{thus} \quad
    \sum_{k=1,2}f_k\,\normal_{S,k}\cdot\mathbf N_{t,k} = \jump{f\,\ipg{\gnormal_{{t}}}{\gnormal_S}}\,\mu_S ,
  \]
  where $\mu_S$ factors out of the sum because it is single-valued on $S$ by \cref{lem:cutface}.
  We now use \cite[Lemma~6.9]{Berggren2023}, the analogue of \eqref{eq:coarea} on faces, which reads
  \[
  \int_{E_t\cap S}q\dS=\int_0^t\!\int_{\Gamma_\tau\cap S}q\,w/\abs{\dnS\varphi_\tau}\dgam\dtau .
  \]
  We take $q = \jump{f\,\ipg{\gnormal_\tau}{\gnormal_S}}\,\mu_S$ above, such that the second term in the right-hand side of \eqref{eq:ibp} becomes the last term in \eqref{eq:frozen}. {The final term follows similarly with $\normal_{\partial D}\cdot\mathbf N_{t}=\langle\gnormal_{{{t}}},\gnormal_{\partial D}\rangle_{g}\ \mu_{\partial D}$ and $q=\ipg{\gnormal_\tau}{\gnormal_{\partial D}}\,\mu_{\partial D}$ in \cite[Lemma~6.9]{Berggren2023}.} Rearranging \eqref{eq:ibp} then gives \eqref{eq:frozen}.
\end{proof}

\begin{theorem}\label{thm:J2}
  Under \cref{ass:reg} with $r=1$,
  \begin{equation}\label{eq:dJ2}
  \begin{aligned}
    \dJ{2}
    =&\int_{\Gamma}\Big(\dot f+\tfrac12\,f\,\trG\dot g\Big)\mu\dS
    \;-\;\int_{\Gamma}\big(\dnu f+\gcurv f\big)\dilspeed\,\sqg\dS\\
    &+\sum_{S\in\Sh}\int_{\Gamma\cap S}\jump{f\,\ipg{\gnormal}{\gnormal_S}}\,
      \dilspeedS\,\mu_S\dgam +\int_{\Gamma\cap \partial D}
      f\,\ipg{\gnormal}{\gnormal_{\partial D}}\,\dilspeedN{\partial D}\,\mu_{\partial D}\dgam,
  \end{aligned}
  \end{equation}
  where $\trG\dot g\coloneqq \tr(\ginv\dot g)-\gnormal\cdot\dot g\,\gnormal$ is the trace of $\dot g$ on the tangent space of $\Gamma$. For $n=2$ the last integral is a point evaluation.
\end{theorem}
\begin{proof}
  Write $\mu[g;\normal]\coloneqq \sqg\,\dualnorm{\normal}$ and split
  \[
    J_2(t)-J_2(0) = \int_\Gamma\big(f_t\,\mu[g_t;\normal]-f\,\mu[g;\normal]\big)\dS +\Big(\int_{\Gamma_t}f_t\,\mu[g_t;\normal_t]\dS-\int_{\Gamma}f_t\,\mu[g_t;\normal]\dS\Big).
  \]
  We start with the first term on the right-hand side of \eqref{eq:dJ2}.
  Since $\mu[g;\normal]^2=\det g\,(\normal\cdot\ginv\normal)$, Jacobi's formula gives, at fixed $\normal$,
  \[
    \partial_t\,\mu[g_t;\normal]\big|_{t=0} =\tfrac12\,\mu\Big(\tr(\ginv\dot g)-\frac{\normal\cdot\ginv\dot g\,\ginv\normal}{\normal\cdot\ginv\normal}\Big) =\tfrac12\,\mu\,\trG\dot g ,
  \]
  uniformly on $\Gamma\cap\overline K$. Hence, by \cref{ass:reg},
  \[
    \frac{f_t\,\mu[g_t;\normal]-f\,\mu[g;\normal]}{t}
    =\frac{f_t-f}{t}\,\mu[g_t;\normal]+f\,\frac{\mu[g_t;\normal]-\mu[g;\normal]}{t}
    \;\longrightarrow\;\Big(\dot f+\tfrac12\,f\,\trG\dot g\Big)\mu
  \]
  uniformly on $\Gamma$, so the first term divided by $t$ tends to the first integral in \eqref{eq:dJ2}.

  We now turn to the second term on the right-hand side of \eqref{eq:dJ2}.
  If $w = 0$, this term vanishes. Otherwise, for fixed $t$ the pair $(f_t,g_t)$ satisfies the hypotheses of \cref{lem:frozen} by \cref{ass:reg}, and the lemma gives
  \[
    \int_{\Gamma_t}f_t\,\mu[g_t;\normal_t]\dS-\int_{\Gamma}f_t\,\mu[g_t;\normal]\dS=-\int_0^tA_\tau(f_t,g_t)\dtau ,
  \]
  where $A_\tau(f,g)$ denotes the bracket in \eqref{eq:frozen},
  \begin{align*}
        A_\tau(f,g)\coloneqq \sum_{K\in\Th}\int_{\Gamma_\tau\cap K}\big(\partial_{\gnormal_\tau}f+\gcurv[\normal_\tau]f\big)\dilspeed[\tau]\,\sqg\dS
    &-\sum_{S\in\Sh}\int_{\Gamma_\tau\cap S}\jump{f\,\ipg{\gnormal_\tau}{\gnormal_S}}\,\dilspeedS[\tau]\,\mu_S\dgam \\
    &-\int_{\Gamma_\tau\cap \partial D}
      f\,\ipg{\gnormal_\tau}{\gnormal_{\partial D}}\,\dilspeedN[\tau]{\partial D}\,\mu_{\partial D}\dgam.
  \end{align*}
  That bracket integrates, over $\Gamma_\tau\cap K$ and $\Gamma_\tau\cap S$, continuous functions of $f$, $\nabla f$, $g$, $\nabla g$, against weights that are bounded uniformly in $\tau$ under \cref{ass:small,ass:vertex}. Hence $\sup_\tau\abs{A_\tau(f_t,g_t)-A_\tau(f,g)}\to0$ by \cref{ass:reg}, and $\tau\mapsto A_\tau(f,g)$ is continuous at $0$ as in the proof of \cref{thm:J1}. Splitting
  \[
    \frac1t\int_0^tA_\tau(f_t,g_t)\dtau
    =\frac1t\int_0^t\big(A_\tau(f_t,g_t)-A_\tau(f,g)\big)\dtau+\frac1t\int_0^tA_\tau(f,g)\dtau
    \;\longrightarrow\;0+A_0(f,g),
  \]
  the first term being bounded by $\sup_\tau\abs{A_\tau(f_t,g_t)-A_\tau(f,g)}$. Since $-A_0(f,g)$ is the sum of the last two terms in \eqref{eq:dJ2}, this completes the proof.
\end{proof}

\begin{remark}[relation to {\cite[Theorem~5.2]{Berggren2023}}]\label{rem:berggren52}
  Berggren \cite{Berggren2023} implicitly requires that $\Gamma\cap\partial D=\emptyset$, this remark pertains to this case.

  As in \cref{rem:berggren51}, one may write $J_2(t) = \int_{\Gamma_t}F_t\dS$ with $F_t \coloneqq  f_t\mu_t$ and ask whether \eqref{eq:dJ2} follows from \cite[Theorem~5.2]{Berggren2023}. The hypotheses of \cref{thm:J2} are weaker than those of that theorem, which asks for $t\mapsto\dot F_t$ continuous on $[0,\tmax]$ with values in $C^1(\Th)$, hence $\dot g \in [C^1(\Th)]^{n\times n}$ instead of the $\dot g \in [C^0(\Th)]^{n\times n}$ of \cref{ass:reg}. Moreover, $\mu_t = \sqrt{g_t} \dualnorm{\normal_t}$ involves the normal of $\Gamma_t$, but the theorem needs $F_t \in C^1(\Th)$ on the whole cells. %
  Under these stronger hypotheses, \cite[Theorem~5.2]{Berggren2023} applies and yields
  \[
    \dJ{2} = \int_\Gamma\Big(\dot F-\dn F\,\dilspeed\Big)\dS
    -\sum_{S\in\Sh} \int_{\Gamma\cap S} \snormal\cdot\jump{F\,\conormal}\,\dilspeedS\dgam.
  \]
  Unlike for the volume functional in \cref{rem:berggren51}, this is not yet \eqref{eq:dJ2}, and the manipulation needed to get there is the proof of \cref{lem:frozen} in a different order. \Cref{lem:frozen} obtains these terms directly by replacing the Euclidean flux field $f\nabla\varphi_\tau/\abs{\nabla\varphi_\tau}$ in the proof of \cite[Theorem~6.11]{Berggren2023} with the metric one, $f\sqg\,\gnormal_\tau$, whose divergence is $\sqg\gcurv$ by \eqref{eq:piola}.
\end{remark}

\begin{remark}\label{rem:new}
  For $g=I$ and a fixed $f$, \cref{thm:J1} is \cite[Theorem~6.7]{Berggren2023} and \eqref{eq:dJ2} is \cite[Theorem~3]{Wegert2025Unfitted} since $\jump{f\,\ipg{\gnormal}{\gnormal_S}}=-\,\psnormal\cdot\jump{\phys f\,\pconormal}$ on the junction by \cref{lem:cutface} (similarly for $\ipg{\gnormal}{\gnormal_{\partial D}}$). Three terms are new. The metric variations $\tfrac12\tr(\ginv\dot g)$ and $\tfrac12\trG\dot g$ are the volume and tangential divergences of a mesh velocity. The term $\gcurv f$ appears in the proof of \cite[Theorem~6.11]{Berggren2023} and is dropped there because the facets are planar.
\end{remark}

\subsection{Manifolds described by several charts}\label{sec:atlas}

The results above are stated for a single parametric domain $D$, which excludes closed manifolds such as spheres or tori. However, they extend naturally to manifolds described by several charts, since \cref{thm:J1,thm:J2} can be applied chart by chart.

Let $\{(D_k,\sigma_k)\}_{k=1}^{\kappa}$ be a finite collection of \emph{charts}, where each $D_k\subset\R^n$ is a bounded polytope with a conforming simplicial triangulation $\mathcal{T}_{h,k}$, and each map $\sigma_k:\overline D_k\to\R^m$ satisfies \cref{ass:map}. The manifold is $\manifold\coloneqq\bigcup_k\sigma_k(\overline D_k)$. We assume that the charts are glued along their boundary faces, as in \cite[Assumption~3.2]{Tambyah2026}.

\begin{assumption}\label{ass:atlas}
  The images $\sigma_k(D_k)$ are pairwise disjoint. Moreover, each boundary face $S$ of $\mathcal{T}_{h,k}$ is either mapped to the boundary of $\manifold$, or \emph{glued} to exactly one boundary face $S'$ of another chart $D_l$, that is, $\sigma_k(S)=\sigma_l(S')$ and the transition map $\sigma_l^{-1}\circ\sigma_k:\overline S\to\overline{S'}$ is affine.
\end{assumption}

A level set is now a collection $\varphi=(\varphi_k)_k$ of piecewise-linear functions on the triangulations $\mathcal{T}_{h,k}$ that is continuous on $\manifold$, that is, $\varphi_k=\varphi_l\circ\sigma_l^{-1}\circ\sigma_k$ on each pair of glued faces. The direction $w=(w_k)_k$ is the hat function of a vertex of the physical mesh: $w_k$ is the hat function of the corresponding vertex of $\mathcal{T}_{h,k}$, or zero if there is none. The functionals are the sums over the charts
\[
  J_i(t)\coloneqq\sum_{k=1}^{\kappa}J_{i,k}(t),\qquad i=1,2,
\]
where $J_{i,k}$ is the functional \eqref{eq:J} on the chart $D_k$, defined by $\varphi_k$, $w_k$, the maps $\sigma_{k,t}$ and the integrands $f_{k,t}$. Since the images of the charts are disjoint, $J_1$ and $J_2$ are the integrals of $\phys f_t$ over the physical domain and interface in $\manifold$.

\begin{corollary}\label{cor:atlas}
  Let the maps $\sigma_{k,t}$ satisfy \cref{ass:atlas} for all $t\in[0,\tmax]$, and let \cref{ass:vertex,ass:small,ass:reg} hold in each chart. Then \eqref{eq:dJ1} and \eqref{eq:dJ2} hold with every term summed over the charts. On each pair of glued faces, the two boundary terms of \eqref{eq:dJ2} add up to a term of the same form as the jump term of an interior face. Hence the glued faces act as interior faces, and only the faces on the boundary of $\manifold$ contribute a boundary term.
\end{corollary}
\begin{proof}
  Each $J_{i,k}$ is a functional of the form \eqref{eq:J} on $D_k$, and $w_k$ is a hat function or zero, so \cref{thm:J1,thm:J2} apply in each chart. The result follows by summing over $k$.
\end{proof}

This extension allows us to handle manifolds that require multiple charts for their parametrisation. This will be used in the numerical experiments of \cref{sec:validation}.

\section{Dilation calculus with a metric: several level sets}\label{sec:multiphase}

Let $\mathcal{L}$ be a finite collection of level-set functions in $V^1_h$. Given $\varphi\in\mathcal{L}$, denote the associated parametric domains and interfaces
\[
\Omega_\varphi\coloneqq\{x\in D:\varphi(x)<0\},\quad\Omega_\varphi^\complement\coloneqq\Omega_{-\varphi},\quad\Gamma_\varphi\coloneqq\{x\in D:\varphi(x)=0\}.
\]
We denote the outward unit normal on $\Gamma_{\varphi}$ to be $\boldsymbol{n}_{\varphi}$. Using the level-set functions in $\mathcal{L}$, the hold-all domain $D$ can be partitioned into $2^{\lvert\mathcal{L}\rvert}$ distinct phases separated by boundaries $\bigcup_{\varphi\in\mathcal{L}}\Gamma_\varphi$. For any subset of functions $\mathcal{A} \subseteq \mathcal{L}$, we denote the uncomplemented intersection of \textit{in} domains as
\[F(\mathcal{A})\coloneqq\bigcap_{f\in\mathcal{A}}\Omega_f.\]

This notation is convenient because any distinct phase can be uniquely expressed in this form by evaluating $F(\hat{\mathcal{L}})$, where $\hat{\mathcal{L}}$ is constructed by choosing either $\varphi$ or $-\varphi$ for each $\varphi \in \mathcal{L}$.

In the same way as \cref{sec:setting}, we denote the physical domains and interface as $\phys{\Omega}_\varphi\coloneqq\sigma(\Omega_\varphi)$, $\phys{\Omega}_\varphi^\complement\coloneqq\sigma(\Omega_\varphi^\complement)$ and $\phys{\Gamma}_\varphi\coloneqq\sigma(\Gamma_\varphi)$. For phases given by $F$, we denote $\phys{F}(\mathcal{L})=\sigma(F(\mathcal{L}))$. Under perturbations $\varphi_{t}\coloneqq\varphi+tw$, we denote the corresponding objects $\Omega_{\varphi,t}$, $\Gamma_{\varphi,t}$, $\boldsymbol{n}_{\varphi,t}$.

We require that \cref{ass:small} and \cref{ass:vertex} both hold for $\Gamma_\varphi$ for any $\varphi\in\mathcal{L}$. Finally, we require that the following assumption hold for the case of several interfaces.

\begin{assumption}\label{ass:multi_ls_intersect}
    Let $\lvert\mathcal{L}\rvert>1$ and $K$ be a cut cell. For all distinct $\varphi\in\mathcal{L}$ and $\psi\in\mathcal{L}$, at any point $x\in K$, $\Gamma_{\varphi}$ intersects at most one other $\Gamma_{\psi}$. Moreover, for a point $x\in\partial K$, no two interfaces intersect, i.e., $\Gamma_{\varphi}\cap\Gamma_\psi\cap\partial K=\emptyset$.
\end{assumption}

\begin{figure}[htbp]
  \centering
  \begin{tikzpicture}[
    >=Latex,
    font=\normalsize,
    curve/.style={thick},
    highlight/.style={line width=2.8pt, cap=butt},
    pointer/.style={->, thick, shorten >=2pt}
]

    \definecolor{mygreen}{rgb}{0.1, 0.8, 0.1}
    \definecolor{myblue}{rgb}{0.1, 0.2, 0.9}
    \definecolor{myred}{rgb}{0.9, 0.1, 0.1}

    \tikzset{
        green inner curve/.style={
            insert path={(-0.1, 2.2) .. controls (-0.85, 0.7) and (-0.85, -0.7) .. (-0.1, -2.2)}
        },
        clip right of green/.style={
            insert path={[green inner curve] -- (4, -2.2) -- (4, 2.2) -- cycle}
        },
        blue solid curve/.style={
            insert path={(-1.5, 0.74) .. controls (-0.2, 0.85) and (1.2, 0.5) .. (2.2, -0.4)}
        },
        clip below blue/.style={
            insert path={[blue solid curve] -- (2.2, -3) -- (-1.5, -3) -- cycle}
        },
        red main curve/.style={
            insert path={(-1.5, -0.95) .. controls (0, -0.9) and (1.3, -0.5) .. (2.1, 0.35)}
        },
        clip above red/.style={
            insert path={[red main curve] -- (2.1, 3) -- (-1.5, 3) -- cycle}
        }
    }

    \begin{scope}
        \clip [clip above red];
        \clip [clip below blue];
        \shade[top color=mygreen!50] [clip right of green];
    \end{scope}

    \draw[mygreen, curve, dashed] (-0.35, 3.0) .. controls (-0.6, 2.65) and (-0.8, 2.2) .. (-0.95, 1.7);
    \draw[mygreen, curve]         (-0.95, 1.7) .. controls (-1.3, 0.5) and (-1.3, -0.7) .. (-0.85, -1.9);
    \draw[mygreen, curve, dashed] (-0.85, -1.9) .. controls (-0.65, -2.4) and (-0.4, -2.8) .. (-0.1, -3.1);
    \node[mygreen, right] at (-0.5, 2.6) {$\Omega_\varphi$};

    \draw[mygreen, curve, dashed] [green inner curve];
    \node[mygreen, right] at (-0.2, -1.8) {$\Omega_{\varphi,t}$};

    \draw[myblue, curve, dashed] (-2.5, 0.6) .. controls (-2.1, 0.67) and (-1.8, 0.71) .. (-1.5, 0.74);
    \draw[myblue, curve]         [blue solid curve];
    \draw[myblue, curve, dashed] (2.2, -0.4) .. controls (2.5, -0.7) and (2.8, -1.1) .. (3.0, -1.6);
    \node[myblue, below right] at (-2.3, 0.6) {$\Omega_\eta$};

    \draw[myred, curve, dashed] (-2.3, -1.0) -- (-1.5, -0.95);
    \draw[myred, curve]         [red main curve] .. controls (2.4, 0.65) and (3.0, 0.7) .. (3.5, 0.55);
    \draw[myred, curve, dashed] (3.5, 0.55) -- (4.25, 0.35);
    \node[myred, below right] at (0.0, -0.75) {$\Omega_\psi$};

    \begin{scope}
        \clip [clip above red];
        \clip [clip below blue];
        \draw[mygreen, highlight] [green inner curve];
    \end{scope}

    \begin{scope}
        \clip [clip right of green];
        \clip [clip below blue];
        \draw[myred, highlight] [red main curve];
    \end{scope}

    \node[right] (label_top) at (0.5, 1.9) {$J_5$: $\Gamma_{\varphi,t} \cap F(\mathcal{L} \setminus \{\varphi\})$};
    \draw[pointer] (label_top.west) .. controls (0.1, 1.9) and (-0.2, 0.8) .. (-0.64, 0.3);

    \node[right] (label_mid) at (2.3, 0.05) {$J_3$: $\Omega_{\varphi,t} \cap F(\mathcal{L} \setminus \{\varphi\})$};
    \draw[pointer] (label_mid.west) .. controls (1.6, 0.0) and (1.1, 0.0) .. (0.5, 0.1);

    \node[right] (label_bot) at (1.3, -2.1) {$J_4$: $\Gamma_\psi \cap \Omega_{\varphi,t} \cap F(\mathcal{L} \setminus \{\varphi, \psi\})$};
    \draw[pointer] (label_bot.north west) .. controls (1.1, -1.5) and (0.9, -0.8) .. (0.55, -0.52);

\end{tikzpicture}
  \caption{An illustration of the parametric integration domains for $J_3$, $J_4$, and $J_5$ for the case of three level-set functions. Different phases and boundaries can be constructed by complementing domains in $F(\mathcal{L})$.}
  \label{fig: multi-phase doms}
\end{figure}
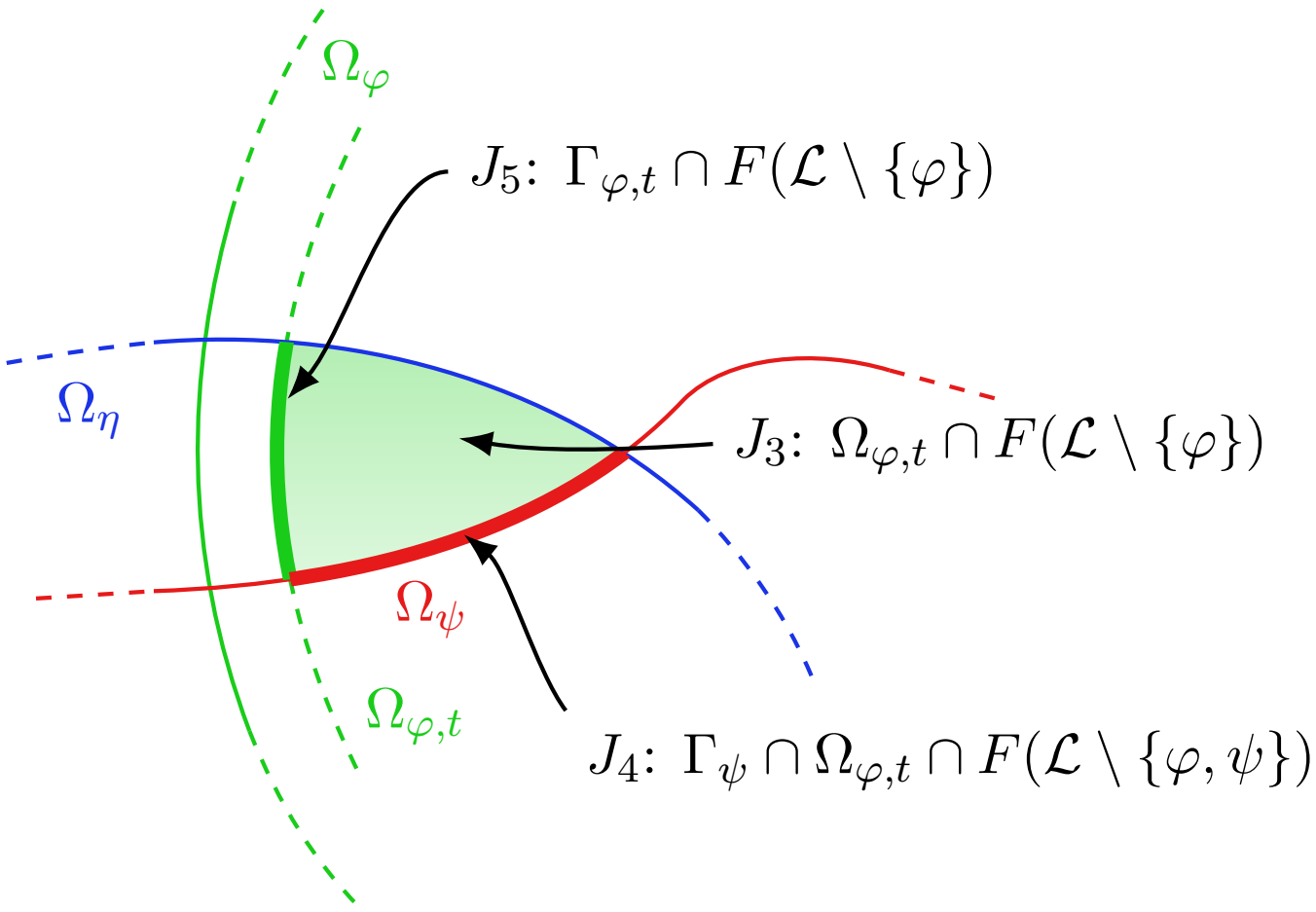

Under \cref{ass:reg}, define the following functionals, where the equalities hold by \cref{lem:physical}:
\begin{equation}\label{eq:J multi}
  \begin{aligned}
  J_3(t) &\coloneqq \int_{\phys{\Omega}_{\varphi,t}\cap \phys{F}(\mathcal{L}\setminus\{\varphi\})}\phys f_t\dpx = \int_{\Omega_{\varphi,t}\cap{F}(\mathcal{L}\setminus\{\varphi\})} f_t\,\sqrt{g_t}\dx, \\
  J_4(t) &\coloneqq \int_{\phys{\Gamma}_\psi\cap\phys{\Omega}_{\varphi,t}\cap \phys{F}(\mathcal{L}\setminus\{\varphi,\psi\})}\phys f_t\dpS = \int_{{\Gamma}_\psi\cap{\Omega}_{\varphi,t}\cap{F}(\mathcal{L}\setminus\{\varphi,\psi\})} f_t\,\mu_{\psi,t}\dS, \\
  J_5(t) &\coloneqq \int_{\phys{\Gamma}_{\varphi,t}\cap \phys{F}(\mathcal{L}\setminus\{\varphi\})}\phys f_t\dpS = \int_{{\Gamma}_{\varphi,t}\cap{F}(\mathcal{L}\setminus\{\varphi\})} f_t\,\mu_{\varphi,t}\dS .
  \end{aligned}
\end{equation}
Here, $J_3$ is a functional defined over the intersection of several domains and $J_4$ and $J_5$ are functionals defined over the boundary of a domain that is intersected with several other domains where a volume is perturbed in $J_4$ and the boundary itself is perturbed in $J_5$. For the case $\lvert\mathcal{L}\rvert=1$, we have the same functionals as in \cref{sec:dilation}, i.e., $J_3(t)\equiv J_1(t)$, $J_5(t)\equiv J_2(t)$, and $J_4(t)$ vanishes. \cref{fig: multi-phase doms} shows an illustration of the integration domains in \cref{eq:J multi} for the case of $\lvert\mathcal{L}\rvert=3$.

\begin{theorem}\label{thm:J3}
  Under \cref{ass:reg} with $r=0$,
  \begin{equation}\label{eq:dJ3}
    \dJ{3}
    =\int_{\Omega_{\varphi}\cap{F}(\mathcal{L}\setminus\{\varphi\})}\Big(\dot f+\tfrac12\,f\,\tr(\ginv\dot g)\Big)\sqg\dx
    \;-\;\int_{\Gamma_{\varphi}\cap{F}(\mathcal{L}\setminus\{\varphi\})} f\,\dilspeed\,\sqg\dS,
  \end{equation}
  where the sign of the second term is positive if $\Omega_\varphi$ is complemented.
\end{theorem}
\begin{proof}
    Let $F_t\coloneqq f_t\sqrt{g_t}$. By \cref{ass:reg} and Jacobi's formula, $(F_t-F)/t$ converges in $C^0(\Th)$ to $\dot F=\big(\dot f+\tfrac12f\tr(\ginv\dot g)\big)\sqg$. If $w=0$ the domain does not move and we are done. Otherwise, $\overline{\Omega}_{\varphi_{t}}\cap F(\mathcal{L}\setminus\{\varphi\})\subseteq \Omega_{\varphi}\cap F(\mathcal{L}\setminus\{\varphi\})$, and so \[(\Omega_{\varphi}\cap F(\mathcal{L}\setminus\{\varphi\}))\setminus (\overline{\Omega}_{\varphi_{t}}\cap F(\mathcal{L}\setminus\{\varphi\}))=E_t\cap F(\mathcal{L}\setminus\{\varphi\}),\]
    where $E_t=\Omega_{\varphi}\setminus\overline{\Omega}_{\varphi,t}$. Thus,
    \[
        J_3(t)-J_3(0)=\int_{\Omega_{\varphi}\cap F(\mathcal{L}\setminus\{\varphi\})}(F_t-F)\dx - \int_{E_t\cap F(\mathcal{L}\setminus\{\varphi\})} F_t \dx .
    \]
    The first term divided by $t$ tends to $\int_\Omega\dot F\dx$. For the second, \cite[Lemma~3.8]{Wegert2026Multiphase} states that, for an open convex polytope $\mathcal{P}\subseteq K$ with $q\in C^0(\overline{\mathcal{E}_t})$,
    \begin{equation}\label{eq: coarea polytopal}
    \int_{E_t\cap\mathcal{P}}q\dx=\int_0^t\!\!\int_{\Gamma_{\varphi,\tau}\cap \mathcal{P}}q\,
    \dilspeed[\tau]\dS\dtau .
    \end{equation}
    In this case, the polytope $\mathcal{P}$ is identified as $F(\mathcal{L}\setminus\{\varphi\})\cap K$, which is convex because cutting the convex polytope $K$ by a plane (i.e., $\Gamma_\psi\cap K$ for $\psi\in\mathcal{L}\setminus\{\varphi\}$) yields convex polytopes \cite[Proposition~3.3]{Wegert2026Multiphase}. From here, the argument is verbatim to the one used in \cref{thm:J1}.

    Finally, the case $\Omega_\varphi$ follows via application of the chain rule using $\Omega_{\varphi}^\complement = \Omega_{-\phi_k}$.
\end{proof}

\begin{theorem}\label{thm:J4}
    Under \cref{ass:reg} with $r=0$,
    \begin{equation}\label{eq:dJ4}
    \dJ{4}=\int_{{\Gamma}_\psi\cap{\Omega}_{\varphi}\cap {F}(\mathcal{L}\setminus\{\varphi,\psi\})}\Big(\dot f+\tfrac12\,f\,\trG\dot g\Big)\mu_\psi\dS\;-\;\int_{{\Gamma}_\psi\cap{\Gamma}_{\varphi}\cap {F}(\mathcal{L}\setminus\{\varphi,\psi\})} f\,\dilspeedN{\psi}\,\mu_\psi\dgam,
    \end{equation}
    where $\normalLS[\psi]\coloneqq \frac{P_{{\psi}}\normal_\varphi}{\abs{P_{{\psi}}\normal_\varphi}}$ with $P_{\psi}\coloneqq I-\normal_\psi\normal_\psi^T$. The sign of the second term is positive if $\Omega_\varphi$ is complemented. For $n=2$ the last integral is a point evaluation.
\end{theorem}
\begin{proof}
    Write $\mu_{\psi}[g]\coloneqq \sqg\,\dualnorm{\normal_\psi}$ and split
  \begin{equation}\label{J4 split}
\begin{aligned}
      J_4(t)-J_4(0) = &\int_{{\Gamma}_\psi\cap{\Omega}_{\varphi,t}\cap{F}(\mathcal{L}\setminus\{\varphi,\psi\})}\big(f_t\,\mu[g_t]-f\,\mu[g]\big)\dS \\&\qquad+\Big(\int_{{\Gamma}_\psi\cap{\Omega}_{\varphi,t}\cap{F}(\mathcal{L}\setminus\{\varphi,\psi\})}f_t\,\mu[g_t]\dS-\int_{{\Gamma}_\psi\cap{\Omega}_{\varphi}\cap{F}(\mathcal{L}\setminus\{\varphi,\psi\})}f_t\,\mu[g_t]\dS\Big).
\end{aligned}
\end{equation}
The first term on the right of \cref{eq:dJ4} follows exactly the same argument as in the proof of \cref{thm:J2}. If $w=0$ the second term vanishes and we're done. Otherwise, observe that ${\Gamma}_\psi\cap\overline{{\Omega}}_{\varphi,t}\cap{F}(\mathcal{L}\setminus\{\varphi,\psi\})\subseteq{\Gamma}_\psi\cap{\Omega}_{\varphi}\cap{F}(\mathcal{L}\setminus\{\varphi,\psi\})$, thus
\[
({\Gamma}_\psi\cap{\Omega}_{\varphi}\cap{F}(\mathcal{L}\setminus\{\varphi,\psi\}))\setminus({\Gamma}_\psi\cap\overline{{\Omega}}_{\varphi,t}\cap{F}(\mathcal{L}\setminus\{\varphi,\psi\}))=E_t\cap{\Gamma}_\psi\cap{F}(\mathcal{L}\setminus\{\varphi,\psi\}),
\]
where $E_t=\Omega_{\varphi}\setminus\overline{\Omega}_{\varphi,t}$. \cref{J4 split} then becomes
\[
  J_4(t)-J_4(0) = \int_{{\Gamma}_\psi\cap{\Omega}_{\varphi,t}\cap{F}(\mathcal{L}\setminus\{\varphi,\psi\})}\big(f_t\,\mu[g_t]-f\,\mu[g]\big)\dS -\int_{{\Gamma}_\psi\cap E_t\cap{F}(\mathcal{L}\setminus\{\varphi,\psi\})}f_t\,\mu[g_t]\dS.
\]
For the second term in \cref{eq:dJ4}, \cite[Lemma~3.13]{Wegert2026Multiphase} states that, for an open convex polytope $\mathcal{P}\subseteq K$ with a plane $\Pi$ intersecting $E_t\cap\overline{\mathcal{P}}$ and $q\in C^0(\overline{\mathcal{E}_t})$,
    \begin{equation}\label{eq: coarea polytopal surf}
    \int_{\Pi\cap{E}_t\cap\overline{\mathcal{P}}}q\dS=\int_0^t\!\!\int_{\Gamma_{\varphi,\tau}\cap \Pi\cap \overline{\mathcal{P}}}q\,
    \dilspeedN[\tau]{\psi}\dgam\dtau .
    \end{equation}
In this case, the polytope $\mathcal{P}$ is identified as $F(\mathcal{L}\setminus\{\varphi,\psi\})\cap K$ (since the latter is convex \cite[Proposition~3.3]{Wegert2026Multiphase}) and the plane $\Pi$ is identified as $\Gamma_{\psi}$ restricted to $K$. Here we use \cref{ass:multi_ls_intersect} to ensure that the intersection $\Gamma_{\psi} \cap \Gamma_{\varphi,\tau}$ does not change to become empty or non-empty for some $t$ depending on whether we take $t\rightarrow0^+$ or $t\rightarrow0^-$.

From here, the argument follows similarly to the one used for \cref{thm:J1}.
\end{proof}

Before we can state the result for $J_5$, we require the analogue of \cref{lem:frozen} for several level-set functions.

\begin{lemma}\label{lem:frozen multiphase}
    Let $w$ be a hat function, $t\in(0,\tmax]$, and let $g$ with the properties of \cref{lem:SigmaG} and $f\in C^1(\Th)$ be independent of $t$. Then
  \begin{equation}\label{eq:frozen multiphase}
  \begin{aligned}
    \int_{\Gamma_{\varphi}\cap F(\mathcal{L}\setminus\{\varphi\})}f\,\mu_{\varphi}\dS&-\int_{\Gamma_{\varphi,t}\cap F(\mathcal{L}\setminus\{\varphi\})}f\,\mu_{\varphi,t}\dS
    =\\&\int_0^t\bigg[\int_{\Gamma_{\varphi,\tau}\cap F(\mathcal{L}\setminus\{\varphi\})}
      \big(\partial_{\gnormal_{\varphi,\tau}}f+\gcurv[\normal_{\varphi,\tau}]f\big)\dilspeed[\tau]\,\sqg\dS
      \\&-\int_{\partial D\cap\Gamma_{\varphi,\tau}\cap F(\mathcal{L}\setminus\{\varphi\})}
      {f\,\ipg{\gnormal_{\varphi,\tau}}{\gnormal_{\partial D}}}\,\dilspeedN[\tau]{\partial D}\,\mu_{\partial D}\dgam
      \\&-\sum_{\psi\in\mathcal{L}\setminus\{\varphi\}}\int_{\Gamma_{\psi}\cap\Gamma_{\varphi,\tau}\cap F(\mathcal{L}\setminus\{\varphi\})}
      s_\psi{f\,\ipg{\gnormal_{\varphi,\tau}}{\gnormal_{\psi}}}\,\dilspeedN[\tau]{\psi}\,\mu_{\psi}\dgam
      \\&-\sum_{S\in\Sh}\int_{S\cap\Gamma_{\varphi,\tau}\cap F(\mathcal{L}\setminus\{\varphi\})}
      \jump{f\,\ipg{\gnormal_{\varphi,\tau}}{\gnormal_S}}\,\dilspeedS[\tau]\,\mu_S\dgam\bigg]\dtau ,
  \end{aligned}
  \end{equation}
  where $\gnormal_{\varphi,\tau}\coloneqq \gnormal[\normal_{\varphi,\tau}]$ and similarly for $\gnormal_{\partial D}$ and $\gnormal_{\psi}$, $\mu_S=\mu[\normal_S]$ and similarly for $\mu_{\partial D}$, $\mu_{\psi}$, $\jump{f\,\ipg{\gnormal_\tau}{\gnormal_S}}=\sum_{k=1,2}f_k\,\langle\gnormal_{\tau,k},\gnormal_{S,k}\rangle_{g_k}$ and $k$ refers to the two neighbors of the face $S$. If the domain corresponding to $\psi\in\mathcal{L}\setminus\{\varphi\}$ is complemented in a configuration $F(\mathcal{L})$, $s_\psi=-1$, otherwise $s_\psi=1$.
\end{lemma}
\begin{proof}
    Let $M_t=E_t\cap F(\mathcal{L}\setminus\{\varphi\})$. Since $M_t\subseteq E_t$, on $M_t$ we can construct $\mathbf{N}_t$ and establish its regularity in exactly the same way as in the proof of \cref{lem:frozen}.

    We then use Gauss--Green on each $M_t\cap K$, i.e.,
    \[\int_{M_t\cap K} \nabla \cdot (f \mathbf N_t) \dx = \int_{\partial (M_t\cap K)} f \mathbf N_t \cdot \normal_{\partial (M_t\cap K)} \dS.\]
    Here, we differ from \cref{lem:frozen} in that $\partial (M_t\cap K)$ is split into: the part interior to the cell but not including the other interfaces or $\partial D$, $(\partial M_t\setminus(F^\partial\cup\partial D))\cap K$, where $F^\partial\coloneqq \bigcup_{\phi\in\mathcal{L}\setminus\{\varphi\}}\Gamma_{\phi}$ is the union of all boundaries except $\Gamma_{\varphi}$; the part on the faces (including $\partial D$), $M_t\cap\partial K$; and the part on the other interfaces, $E_t\cap F(\mathcal{L}\setminus\{\varphi,\psi\})\cap\Gamma_{\psi}\cap K$, for each $\psi\in\mathcal{L}$. As in the proof of \cref{lem:frozen}, taking the product rule for the divergence, and summing over the cells, as in \cite[Eq. (66)]{Wegert2026Multiphase}, gives
  \begin{equation}\label{eq:ibp_multi-phase}
\begin{aligned}
    \sum_{K\in\Th}&\int_{M_t\cap K}\big(f\,\nabla\cdot\mathbf N_t+\mathbf N_t\cdot\nabla f\big)\dx
    =\int_{\partial M_t\setminus(F^\partial\cup\partial D)}f\,\normal_E\cdot\mathbf N_t\dS
    +\int_{M_t\cap \partial D }f\,\normal_{\partial D}\cdot\mathbf N_{t}\dS
    \\&+\sum_{\psi\in\mathcal{L}\setminus\{\varphi\}}\int_{E_t\cap F(\mathcal{L}\setminus\{\varphi,\psi\})\cap\Gamma_\psi}s_\psi f\,\normal_{\psi}\cdot\mathbf N_{t,k}\dS
    +\sum_{S\in\Sh}\int_{M_t\cap S}\sum_{k=1,2}f_k\,\normal_{S,k}\cdot\mathbf N_{t,k}\dS ,
\end{aligned}
  \end{equation}
  where $s_\psi=1$. When the domain corresponding to $\psi\in\mathcal{L}\setminus\{\varphi\}$ is complemented in a configuration $F(\mathcal{L})$, $s_\psi=-1$.

By \cref{eq:divnu} and \cref{eq: coarea polytopal}, the left-hand side of \cref{eq:ibp_multi-phase} is the first sum in \cref{eq:frozen multiphase}. Similarly to \cref{lem:frozen}, up to a null set $\partial M_t\setminus(F^\partial\cup\partial D) = \Gamma^+ \cup \Gamma_t^+$, where
  \[
   \Gamma^+ = (\Gamma_{\varphi} \cap \{ w>0 \}\cap F(\mathcal{L}\setminus\{\varphi\}))\setminus(F^\partial\cup\partial D) \ , \ \Gamma_t^+ = (\Gamma_{\varphi,t} \cap \{ w>0 \}\cap F(\mathcal{L}\setminus\{\varphi\}))\setminus(F^\partial\cup\partial D) .
  \]
  Thus, by the same argument in Step 4 of \cref{lem:frozen}, we have
  \[
    \int_{\partial M_t\setminus(F^\partial\cup\partial D)}f\,\normal_E\cdot\mathbf N_t\dS=\int_{\Gamma_{\varphi}\cap F(\mathcal{L}\setminus\{\varphi\})}f\,\mu_{\varphi}\dS-\int_{\Gamma_{\varphi,t}\cap F(\mathcal{L}\setminus\{\varphi\})}f\,\mu_{\varphi,t}\dS.
  \]
  Furthermore, by the same argument as in Step 4 of \cref{lem:frozen},
  \begin{gather*}
    \normal_{\partial D}\cdot\mathbf N_{t}=\langle\gnormal_{\varphi,t},\gnormal_{\partial D}\rangle_{g}\ \mu_{\partial D},\quad \normal_{\psi}\cdot\mathbf N_{t}=\langle\gnormal_{\varphi,t},\gnormal_{\psi}\rangle_{g}\ \mu_{\psi}
    ,\\
    \sum_{k=1,2}f_k\,\normal_{S,k}\cdot\mathbf N_{t,k} = \jump{f\,\ipg{\gnormal_{\varphi,t}}{\gnormal_S}}\,\mu_S.
\end{gather*}
For the last three terms on the right-hand side of \cref{eq:ibp_multi-phase}, \cref{{eq: coarea polytopal surf}}  again applies via \cite[Lemma~3.13]{Wegert2026Multiphase}. In particular,
\begin{itemize}
    \item on $M_t\cap\partial D$, the polytope $\mathcal{P}$ and plane $\Pi$ are identified as $F(\mathcal{L}\setminus\{\varphi\})\cap K$ and $\partial D$ restricted to $K$, respectively;
    \item on $E_t\cap F(\mathcal{L}\setminus\{\varphi,\psi\})\cap\Gamma_\psi$, the polytope $\mathcal{P}$ and plane $\Pi$ are identified as $F(\mathcal{L}\setminus\{\varphi,\psi\})\cap K$ and $\Gamma_{\psi}$ restricted to $K$, respectively; and
    \item on $M_t\cap S$, the polytope $\mathcal{P}$ and plane $\Pi$ are identified as $F(\mathcal{L}\setminus\{\varphi\})\cap K$ and $S$, respectively.
\end{itemize}
Here we use \cref{ass:multi_ls_intersect} to ensure that the intersection $\Gamma_{\psi} \cap \Gamma_{\varphi,\tau}$ does not change to become empty or non-empty for some $t$ depending on whether we take $t\rightarrow0^+$ or $t\rightarrow0^-$. Applying \cref{{eq: coarea polytopal surf}} to the last three terms in \cref{eq:ibp_multi-phase} and rearranging gives \cref{eq:frozen multiphase}.
\end{proof}
\begin{theorem}\label{thm:J5}
Under \cref{ass:reg} with $r=1$,
  \begin{equation}\label{eq:dJ5}
\begin{aligned}
    \dJ{5}
    &=\int_{\Gamma_{\varphi}\cap{F}(\mathcal{L}\setminus\{\varphi\})}\Big(\dot f+\tfrac12\,f\,\trG\dot g\Big)\mu_{\varphi}\dS
    \\&-\int_{\Gamma_{\varphi}\cap F(\mathcal{L}\setminus\{\varphi\})}
      \big(\partial_{\gnormal_{\varphi}}f+\gcurv[\normal_{\varphi}]f\big)\dilspeed\,\sqg\dS
      \\&+\int_{\partial D\cap\Gamma_{\varphi}\cap F(\mathcal{L}\setminus\{\varphi\})}
      {f\,\ipg{\gnormal_{\varphi}}{\gnormal_{\partial D}}}\,\dilspeedN{\partial D}\,\mu_{\partial D}\dgam
      \\&+\sum_{\psi\in\mathcal{L}\setminus\{\varphi\}}\int_{\Gamma_{\psi}\cap\Gamma_{\varphi}\cap F(\mathcal{L}\setminus\{\varphi\})}
      s_\psi{f\,\ipg{\gnormal_{\varphi}}{\gnormal_{\psi}}}\,\dilspeedN{\psi}\,\mu_{\psi}\dgam
      \\&+\sum_{S\in\Sh}\int_{S\cap\Gamma_{\varphi}\cap F(\mathcal{L}\setminus\{\varphi\})}
      \jump{f\,\ipg{\gnormal_{\varphi}}{\gnormal_S}}\,\dilspeedS\,\mu_S\dgam,
\end{aligned}
  \end{equation}
For $n=2$ the last thee integrals are point evaluations.
\end{theorem}
\begin{proof}
    Write $\mu[g;\normal_{\varphi}]\coloneqq \sqg\,\dualnorm{\normal_\varphi}$ and split
  \begin{equation*}%
\begin{aligned}
      J_5(t)-J_5(0) = &\int_{{\Gamma}_{\varphi}\cap{F}(\mathcal{L}\setminus\{\varphi\})}\big(f_t\,\mu[g_t;\normal_{\varphi}]-f\,\mu[g;\normal_{\varphi}]\big)\dS \\&\qquad+\Big(\int_{{\Gamma}_{\varphi,t}\cap{F}(\mathcal{L}\setminus\{\varphi\})}f_t\,\mu[g_t;\normal_{\varphi,t}]\dS-\int_{{\Gamma}_{\varphi}\cap{F}(\mathcal{L}\setminus\{\varphi\})}f_t\,\mu[g_t;\normal_{\varphi}]\dS\Big).
\end{aligned}
\end{equation*}
    From here, the proof follows similarly to \cref{thm:J2} using \cref{lem:frozen multiphase} and with the addition of \cref{ass:multi_ls_intersect}.
\end{proof}

\begin{remark}[Extension to several charts]
  The extension to several charts of \cref{sec:atlas} applies to \cref{thm:J3,thm:J4,thm:J5} by the same argument.
\end{remark}

\section{Numerical validation}\label{sec:validation}

In this section, we provide numerical validation of the theoretical results presented above. We use Julia and the Gridap ecosystem \cite{Badia2020,Verdugo2022} for the implementation. In particular, we use GridapEmbedded \cite{GridapEmbedded} and GridapTopOpt \cite{Wegert2025Unfitted,Wegert2026Multiphase} for unfitted finite elements and automatic differentiation methods.

\begin{figure}[t]
    \centering
    \begin{subfigure}{1\textwidth}
        \centering
        \begin{tikzpicture}[>=Stealth]
            \node[inner sep=0pt] (img1) {\includegraphics[width=0.3\textwidth]{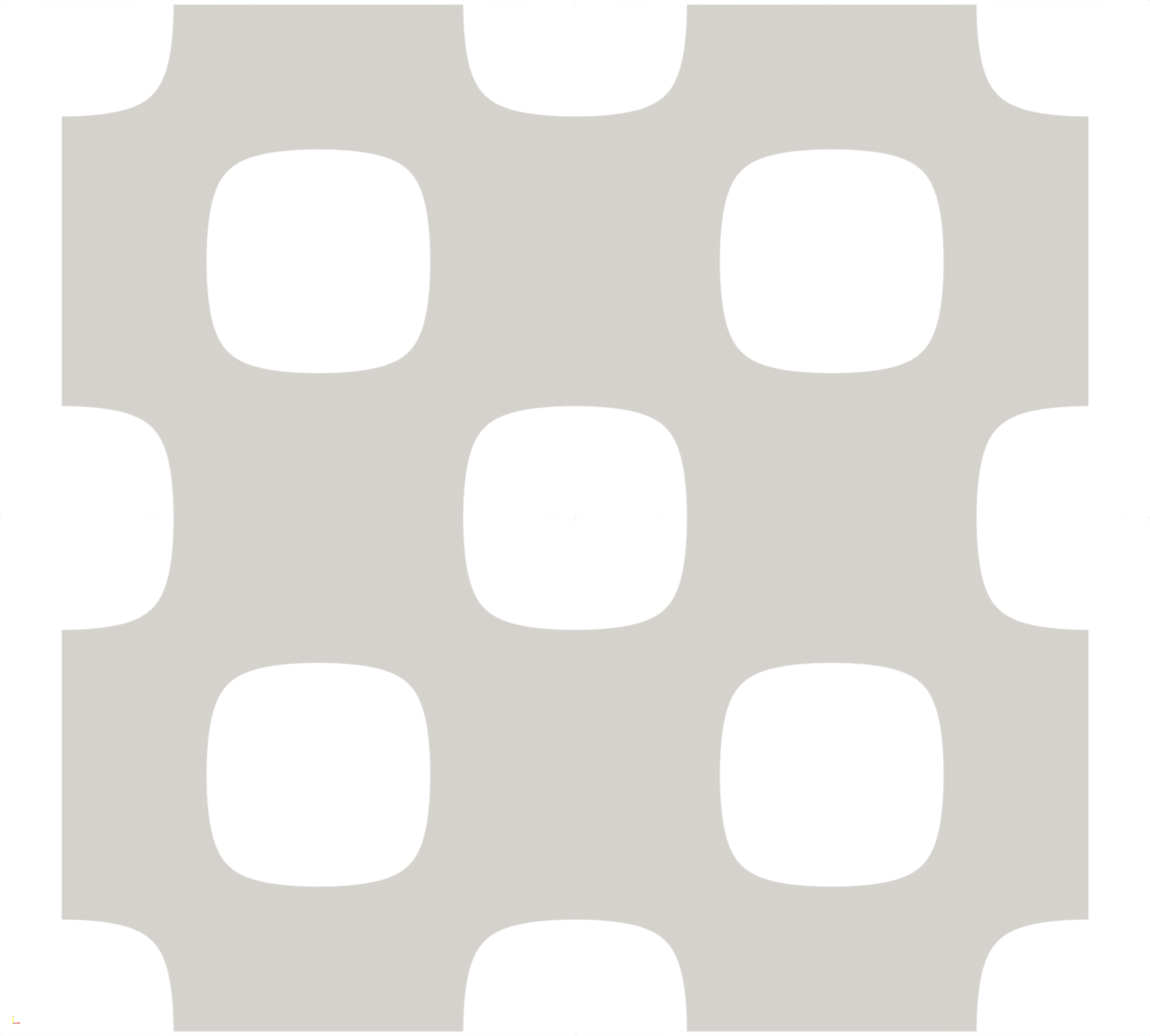}\hspace{0.1\textwidth}};
            \node[inner sep=0pt, anchor=west] (img2) at ($(img1.east)+(0.15\textwidth,0)$) {\hspace{0.1\textwidth}\includegraphics[width=0.3\textwidth]{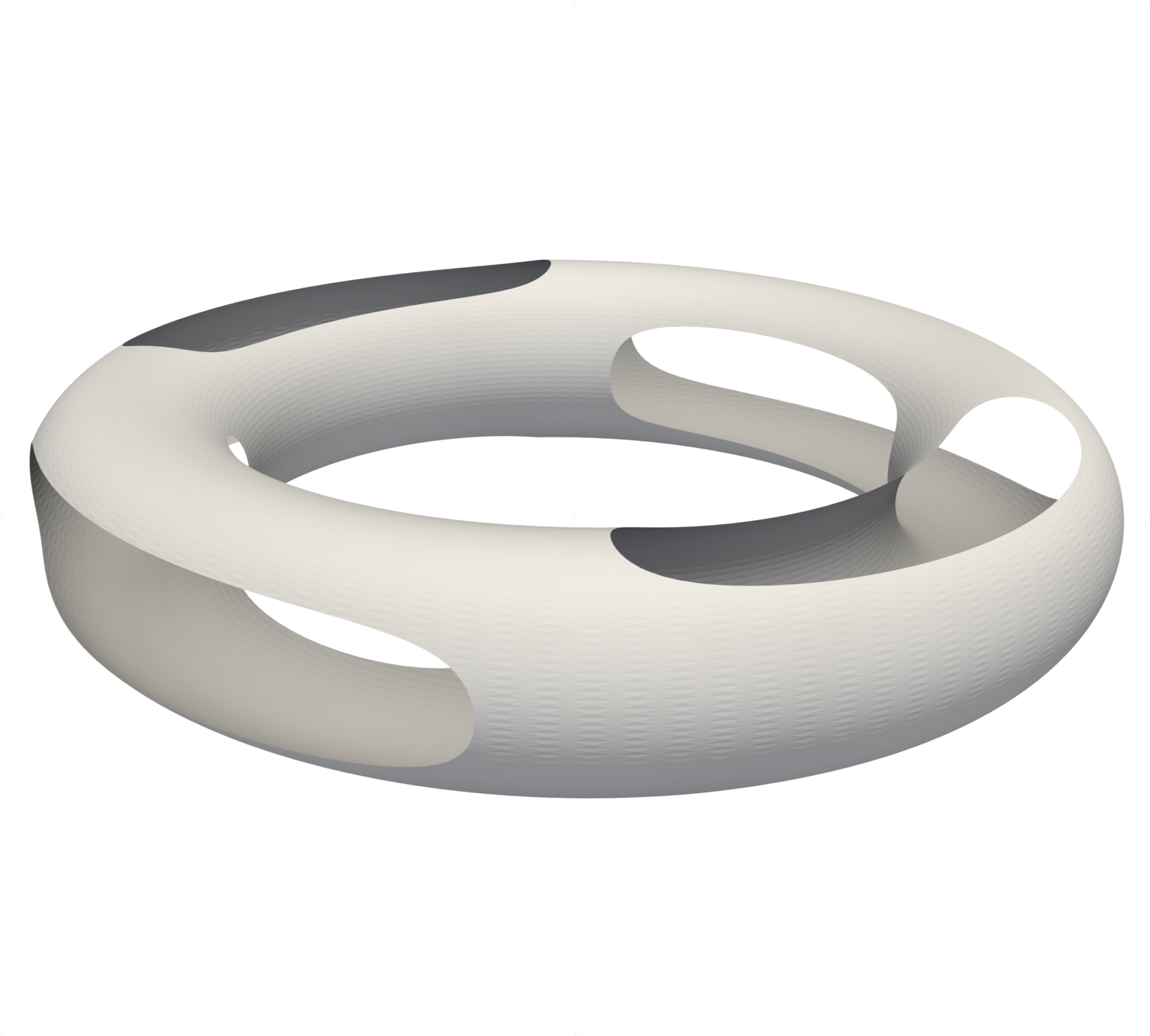}};
            \draw[->, thick] ([xshift=0.05\textwidth]img1.east) -- ([xshift=0.05\textwidth]img2.west) node[midway, above] {$\sigma^{{\rm torus}}_{h,t}$};
        \end{tikzpicture}
        \caption{$\sigma^{{\rm torus}}_{h,t}$ with $\varphi(u)=\cos(2u_1-2\pi)\cos(2u_2-2\pi)-0.2$}
        \label{fig: torus single-phase parametric to physical}
    \end{subfigure}
        \begin{subfigure}{1\textwidth}
        \centering
        \begin{tikzpicture}[>=Stealth]
            \node[inner sep=0pt] (img1) {\includegraphics[width=0.4\textwidth]{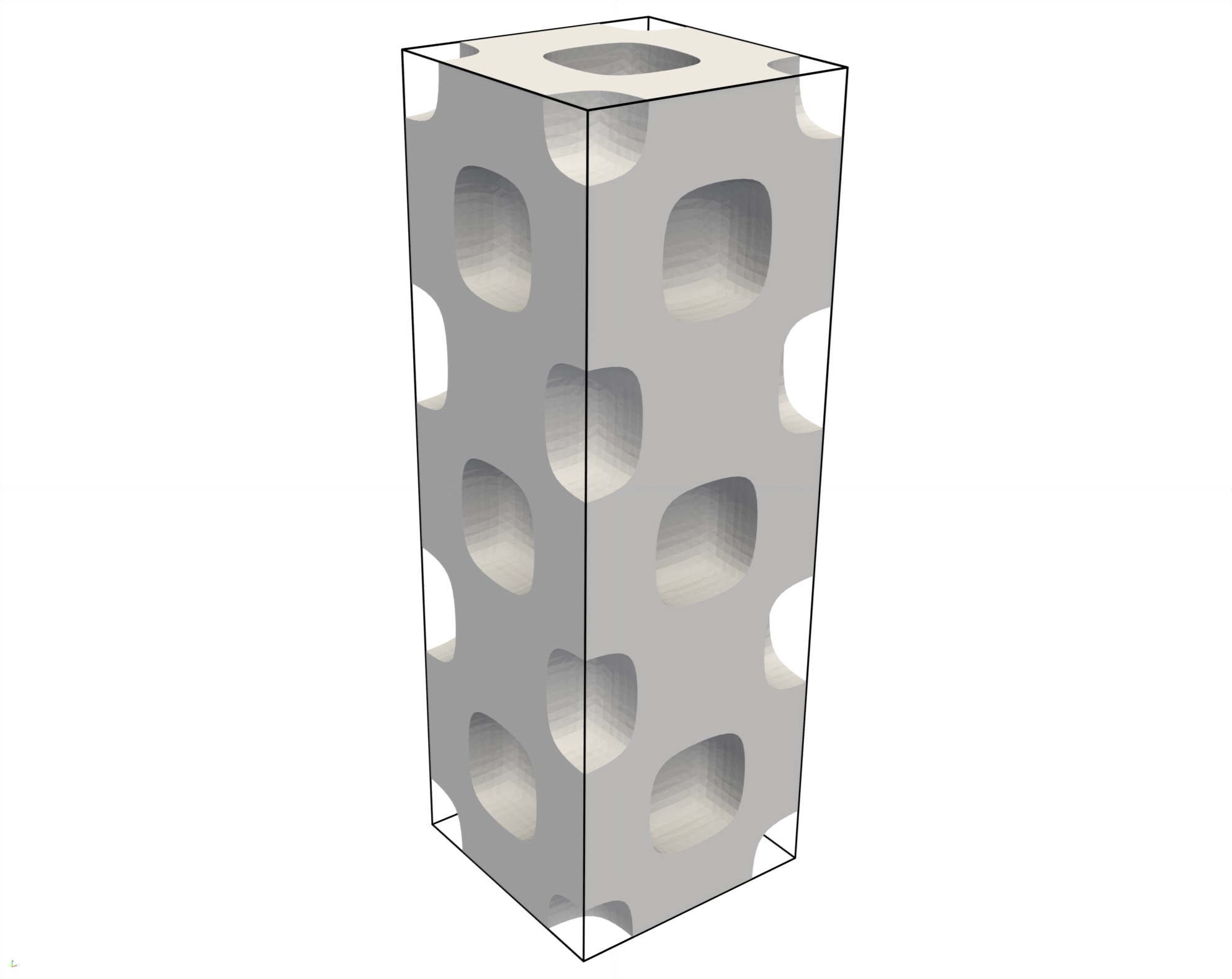}};
            \node[inner sep=0pt, anchor=west] (img2) at ($(img1.east)+(0.15\textwidth,0)$) {\includegraphics[width=0.4\textwidth]{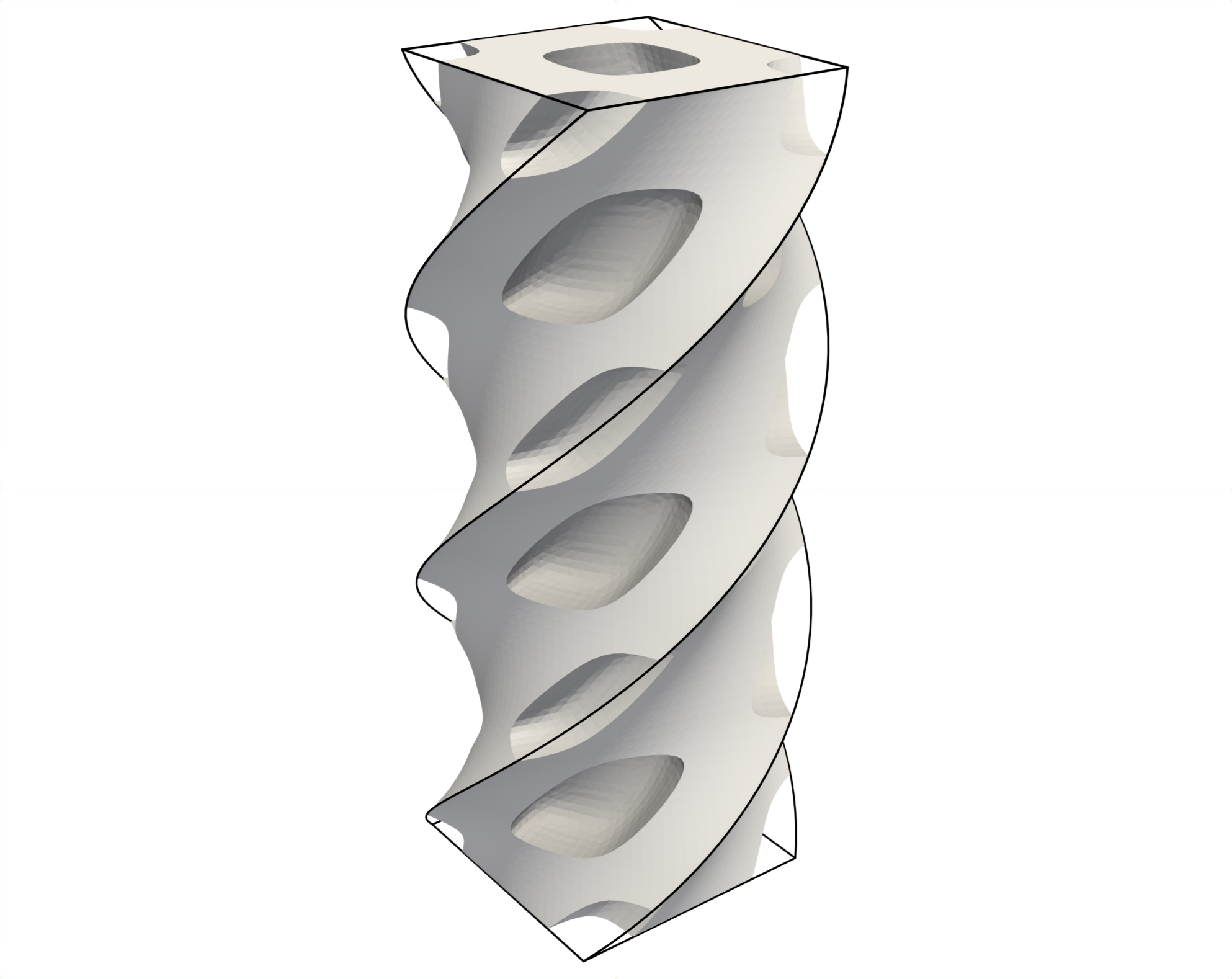}};
            \draw[->, thick] ([xshift=2pt]img1.east) -- ([xshift=-2pt]img2.west) node[midway, above] {$\sigma^{{\rm torsion}}_{h,t}$};
        \end{tikzpicture}
        \caption{$\sigma^{{\rm torsion}}_{h,t}$ with $\varphi(x)=\cos(\pi x_1)\cos(\pi x_2)\cos(\pi x_3)-0.2$}
        \label{fig: torsion single-phase parametric to physical}
    \end{subfigure}
    \caption{The maps $\sigma^{{\rm torus}}_{h,t}$ and $\sigma^{{\rm torsion}}_{h,t}$ at $t=0$ and the parametric and physical domains defined by linear interpolations of the level-set functions, $\varphi_h$.}
    \label{fig: single-phase setup}

    \captionof{table}{Maximum relative differences for the results of \cref{thm:J1} and \cref{thm:J2} compared to finite differences and automatic differentiation. We denote $r$ to be the integration order. To reduce computation for the finite difference case, directional derivatives are computed in direction $w=1$.} 
    \label{tab:verify single-phase}
    \footnotesize
    \begin{tabular}{c|c|c|c|c|c}
        \multicolumn{1}{c}{} & & \multicolumn{2}{c|}{vs. FDM} & \multicolumn{2}{c}{vs. AD} \\ \hline
        $r$ & \diagbox{Case}{Map} & $\sigma^{{\rm torus}}_{h,t}$  & $\sigma^{{\rm torsion}}_{h,t}$  & $\sigma^{{\rm torus}}_{h,t}$  & $\sigma^{{\rm torsion}}_{h,t}$  \\ \hline
        4 & $J_1$ & 2.8e-09 & 7.3e-11 & 2.9e-10 & 1.3e-13 \\ \cline{2-6}
          & $J_2$ & 6.8e-10 & 8.7e-10 & 3.6e-12 & 4.4e-10 \\ \hline
        6 & $J_1$ & 9.8e-10 & 2.4e-10 & 4.1e-14 & 1.2e-13 \\ \cline{2-6}
          & $J_2$ & 1.2e-09 & 7.2e-10 & 1.1e-14 & 1.2e-12 \\ \hline
        8 & $J_1$ & 4.5e-10 & 2.7e-09 & 3.1e-14 & 6.8e-14 \\ \cline{2-6}
          & $J_2$ & 1.2e-09 & 6.9e-10 & 1.0e-14 & 1.3e-12 \\ \hline
        10 & $J_1$ & 3.1e-09 & 1.3e-09 & 3.2e-14 & 6.0e-14 \\ \cline{2-6}
         & $J_2$ & 4.5e-10 & 9.3e-10 & 1.1e-14 & 1.3e-12 \\ \hline
    \end{tabular}
\end{figure}

We define the maps $\sigma^{{\rm torus}}_t:U\subset\mathbb{R}^2\mapsto\mathbb{R}^3$ and $\sigma^{{\rm torsion}}_t:D\subset\mathbb{R}^3\mapsto\mathbb{R}^3$ to be:
\[
\sigma^{{\rm torus}}_t(u)=\begin{pmatrix}
(1 + (t+a)\cos(u_2))\cos(u_1)\\ (1 + (t+a)\cos(u_2))\sin(u_1)\\ (t+a)\sin(u_2)
\end{pmatrix},\qquad
\sigma^{{\rm torsion}}_t(x)=\begin{pmatrix}
    x_1\cos((t+b) x_3) - x_2\sin((t+b) x_3)\\
    x_1\sin((t+b) x_3) + x_2\cos((t+b) x_3)\\
    x_3
\end{pmatrix}
\]
where $U=(0,2\pi)^2$, $D=[-1,1]\times[-1,1]\times[0,6]$, $a=0.25$, and $b=\pi/4$. We cover $U$ and $D$ with simplicial triangulations of 40,000 elements and 1,125,000 elements, respectively. We denote the nodal interpolations of these maps to be $\sigma^{{\rm torus}}_{h,t}\in[V_{h}^2]^3$ and $\sigma^{{\rm torsion}}_{h,t}\in[V_h^2]^3$. \cref{fig: single-phase setup} shows the maps at $t=0$, as well as the parametric and physical domains for prescribed level-set functions. On the triangulations of both $U$ and $D$, we take $f$ to be a discontinuous, piecewise-linear function with nodal values $f_i=\sin(7i)$ where $i$ corresponds to the $i^{\rm th}$ basis function. For all results, we assume that the maps $\sigma^{{\rm torus}}_{h,t}$ and $\sigma^{{\rm torsion}}_{h,t}$ are perturbed with the same $t$ as the level-set functions. Finally, numerical integration is performed on non-conforming meshes that result from cutting the background mesh with the zero of the level-set functions.

For the case of a single level-set function, \cref{tab:verify single-phase} gives the maximum relative differences between the results of \cref{thm:J1} and \cref{thm:J2} and finite differences and automatic differentiation. We state the results for different integration orders, $r$, for the quadrature rules. The results show that the formulas derived in \cref{sec:dilation} are consistent with finite differences and automatic differentiation.

\begin{figure}[t]
    \centering
        \begin{subfigure}{0.4\textwidth}
        \centering
        \includegraphics[width=\textwidth]{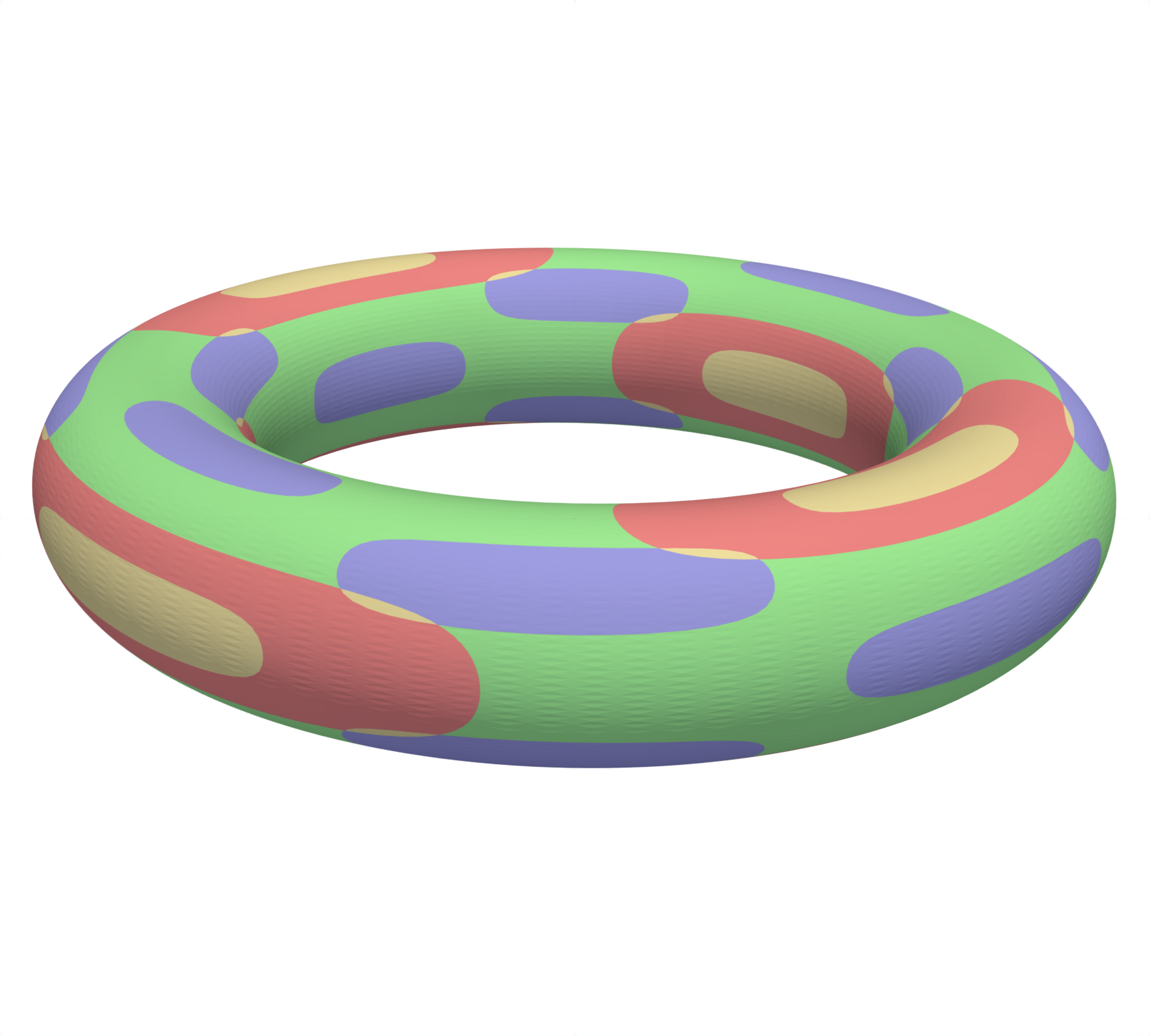}
        \caption{$\sigma^{{\rm torus}}_{h,t}$}
        \label{fig: torus multi-phase physical}
    \end{subfigure}
        \begin{subfigure}{0.45\textwidth}
        \centering
        \includegraphics[width=\textwidth]{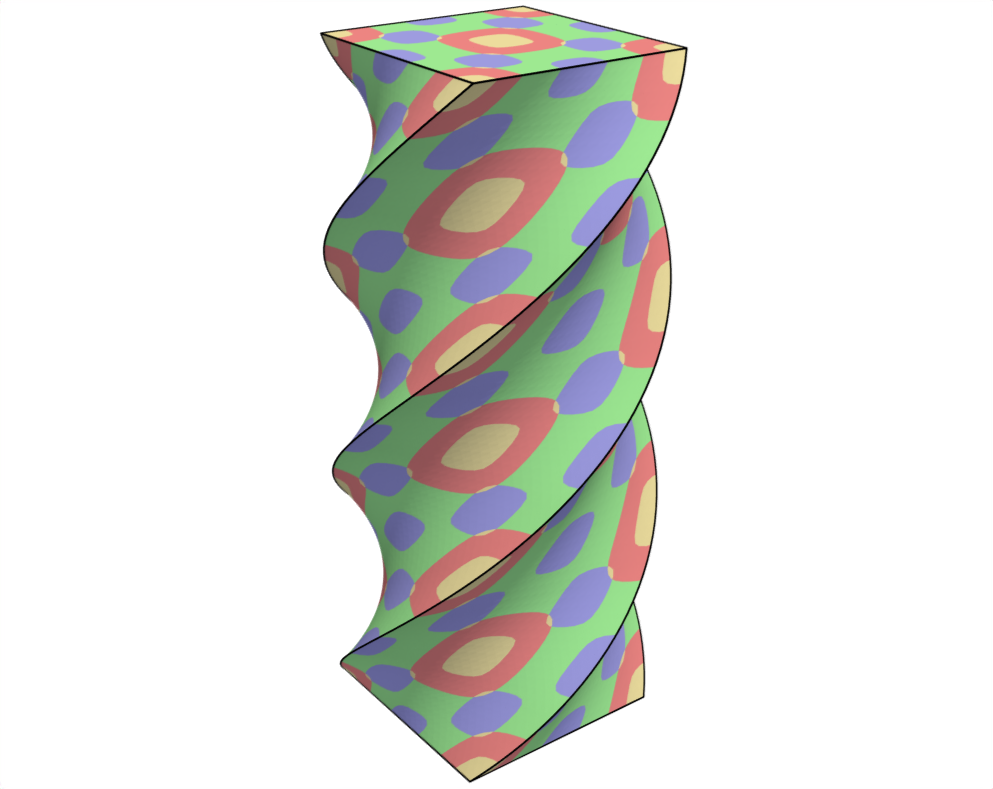}
        \caption{$\sigma^{{\rm torsion}}_{h,t}$}
        \label{fig: torsion multi-phase physical}
    \end{subfigure}
    \caption{The result of applying the maps $\sigma^{{\rm torus}}_{h,t}$ and $\sigma^{{\rm torsion}}_{h,t}$ at $t=0$ to the phases defined by the linear interpolants of two level-set function $\varphi$ and $\psi$, i.e., $\Omega_{\varphi_h}\cap\Omega_{\psi_h}$ (green), $\Omega_{\varphi_h}\cap\Omega_{\psi_h}^\complement$ (blue), $\Omega_{\varphi_h}^\complement\cap\Omega_{\psi_h}$ (red), $\Omega_{\varphi_h}^\complement\cap\Omega_{\psi_h}^\complement$ (yellow). $\varphi$ are as in \cref{fig: single-phase setup} while $\psi(u)=\cos(4u_1-4\pi)\cos(4u_2-4\pi)-0.2$ for $\sigma^{{\rm torus}}_{h,t}$ and $\psi(x)=\cos(2\pi x_1)\cos(2\pi x_2)\cos(2\pi x_3)-0.2$ for $\sigma^{{\rm torsion}}_{h,t}$.}
    \label{fig: multi-phase setup}

    \captionof{table}{Maximum relative difference for the results of \cref{thm:J3}, \cref{thm:J4}, and \cref{thm:J5} compared to finite differences and automatic differentiation for the case of two level-set functions, where $\varphi_h$ and the map are perturbed. Here, the integration order is taken to be $r=6$. The second column denotes the integration domain for the corresponding functional in the first column.}
    \label{tab:verify multi-phase varphi}
    \footnotesize
    \begin{tabular}{cc|c|c|c|c}
        & & \multicolumn{2}{c|}{vs. FDM} & \multicolumn{2}{c}{vs. AD} \\ \hline
        Case & \multicolumn{1}{|c|}{\diagbox{Int. domain}{Map}} & $\sigma^{{\rm torus}}_h$  & $\sigma^{{\rm torsion}}_h$  & $\sigma^{{\rm torus}}_h$  & $\sigma^{{\rm torsion}}_h$  \\ \hline
        $J_3$ (\cref{thm:J3}) & \multicolumn{1}{|c|}{$\Omega_\varphi\cap\Omega_\psi$}    & 3.2e-09 & 1.1e-10 & 2.2e-14 &5.0e-14 \\ \cline{2-6}
         & \multicolumn{1}{|c|}{$\Omega_\varphi\cap\Omega_\psi^\complement$}             & 9.8e-09 & 2.3e-08 & 1.2e-13 &8.6e-13 \\ \cline{2-6}
         & \multicolumn{1}{|c|}{$\Omega_\varphi^\complement\cap\Omega_\psi$}             & 3.1e-09 & 1.0e-09 & 4.8e-14 &3.3e-15 \\ \cline{2-6}
         & \multicolumn{1}{|c|}{$\Omega_\varphi^\complement\cap\Omega_\psi^\complement$} & 6.9e-09 & 1.4e-08 & 2.8e-15 &1.6e-12 \\ \hline
        $J_4$ (\cref{thm:J4}) & \multicolumn{1}{|c|}{$\Omega_\varphi\cap\Gamma_\psi$}    & 2.2e-09 & 1.5e-09 & 1.2e-13 &4.3e-14 \\ \cline{2-6}
         & \multicolumn{1}{|c|}{$\Omega_\varphi^\complement\cap\Gamma_\psi$}             & 1.7e-09 & 2.1e-09 & 2.1e-13 &9.0e-14 \\ \hline
        $J_5$ (\cref{thm:J5}) & \multicolumn{1}{|c|}{$\Gamma_\varphi\cap\Omega_\psi$}    & 2.6e-09 & 7.5e-10 & 2.5e-15 &2.9e-13 \\ \cline{2-6}
         & \multicolumn{1}{|c|}{$\Gamma_\varphi\cap\Omega_\psi^\complement$}             & 1.4e-09 & 2.4e-08 & 7.2e-16 &1.3e-11 \\ \hline
    \end{tabular}

    \captionof{table}{The same as \cref{tab:verify multi-phase varphi} except $\psi_h$ and the map are perturbed.}
    \label{tab:verify multi-phase psi}
    \footnotesize
    \begin{tabular}{cc|c|c|c|c}
        & & \multicolumn{2}{c|}{vs. FDM} & \multicolumn{2}{c}{vs. AD} \\ \hline
        Case & \multicolumn{1}{|c|}{\diagbox{Int. domain}{Map}} & $\sigma^{{\rm torus}}_h$  & $\sigma^{{\rm torsion}}_h$  & $\sigma^{{\rm torus}}_h$  & $\sigma^{{\rm torsion}}_h$  \\ \hline
        $J_3$ (\cref{thm:J3}) & \multicolumn{1}{|c|}{$\Omega_\varphi\cap\Omega_\psi$}    & 1.6e-09 & 2.8e-09 & 1.4e-13 & 2.7e-14 \\ \cline{2-6}
         & \multicolumn{1}{|c|}{$\Omega_\varphi\cap\Omega_\psi^\complement$}             & 7.9e-09 & 1.7e-09 & 7.6e-14 & 1.1e-13 \\ \cline{2-6}
         & \multicolumn{1}{|c|}{$\Omega_\varphi^\complement\cap\Omega_\psi$}             & 2.6e-11 & 7.4e-10 & 4.3e-14 & 4.2e-15 \\ \cline{2-6}
         & \multicolumn{1}{|c|}{$\Omega_\varphi^\complement\cap\Omega_\psi^\complement$} & 2.5e-09 & 1.5e-09 & 3.7e-14 & 1.3e-14 \\ \hline
        $J_4$ (\cref{thm:J4}) & \multicolumn{1}{|c|}{$\Gamma_\varphi\cap\Omega_\psi$}    & 7.9e-09 & 1.5e-09 & 2.2e-13 & 4.3e-14 \\ \cline{2-6}
         & \multicolumn{1}{|c|}{$\Gamma_\varphi\cap\Omega_\psi^\complement$}             & 1.0e-08 & 2.1e-09 & 4.0e-13 & 9.0e-14 \\ \hline
        $J_5$ (\cref{thm:J5}) & \multicolumn{1}{|c|}{$\Omega_\varphi\cap\Gamma_\psi$}    & 1.3e-09 & 4.8e-09 & 5.9e-14 & 1.5e-13 \\ \cline{2-6}
         & \multicolumn{1}{|c|}{$\Omega_\varphi^\complement\cap\Gamma_\psi$}             & 5.7e-10 & 5.0e-09 & 5.2e-14 & 2.5e-13\\ \hline
    \end{tabular}
\end{figure}

For the case of multiple level-set functions, we consider two level-set functions, $\varphi_h$ and $\psi_h$, for each of the maps $\sigma^{{\rm torus}}_{h,t}$ and $\sigma^{{\rm torsion}}_{h,t}$. \cref{fig: multi-phase setup} shows the resulting phases in the physical domain. In \cref{tab:verify multi-phase varphi} and \cref{tab:verify multi-phase psi}, we give the maximum relative differences between the results of \cref{thm:J3}, \cref{thm:J4}, and \cref{thm:J5} compared to finite differences as well as automatic differentiation. As in the case of a single level-set function, the results show that the formulas derived in \cref{sec:multiphase} are consistent. For all cases, automatic differentiation is more accurate than finite differences, as expected.

\section{Conclusion}\label{sec:conclusion}

In this paper, we presented a generalisation of Berggren's shape calculus \cite{Berggren2023} to embedded manifolds and deformed domains defined by one or more level-set functions. All computations in this paper are carried out on the parametric domain, meaning that they can be computed using standard finite element libraries. The resulting framework is general and can be used to compute shape sensitivity information in the context of surfaces, shells, and deformed geometries. We validated the theoretical results with numerical experiments, confirming that the directional derivatives are exact. Although the approach presented here is readily-suited to unfitted discretisations, it is also applicable to conforming meshes that are immersed in a background mesh.

In future, we plan to apply our framework to the isoparametric method of Lehrenfeld \cite{Lehrenfeld2016,LehrenfeldReusken2018}, enabling the computation of discretise-then-differentiate shape derivatives for high order geometries. This is of particular interest for shape optimisation problems where the interface resolution is critical, such as for multi-physics systems.

\section*{Acknowledgements}

The authors would like to thank Prof. Santiago Badia and A/Prof. Vivien Challis for their helpful comments and suggestions. This work was supported by an AustMS Lift-off Fellowship.

\section*{AI disclosure}

The authors declare usage of large language models (Claude and Gemini) in the preparation of this manuscript. Their usage includes improving the text in terms of language, grammar and clarity, as a tool to produce the TikZ figures, and finally for mathematical proof-reading and verification. The authors confirm that the initial idea, as well as all scientific content, was developed and verified by them. The authors retain full accountability and responsibility for the content of the manuscript.

\printbibliography
\end{document}